\documentclass[twoside,11pt]{article}
\usepackage[preprint,abbrvbib]{jmlr2e}

\usepackage[ruled,vlined,linesnumbered]{algorithm2e}
\usepackage{booktabs}
\usepackage{subcaption}
\usepackage{multirow}
\usepackage{rotating}
\usepackage{longtable}
\usepackage{pdflscape}
\IfFileExists{placeins.sty}{%
  \usepackage{placeins}%
}{%
  \newcommand{\FloatBarrier}{\par}%
}
\usepackage{mathtools}
\usepackage{tabularx}
\usepackage{microtype}
\usepackage{bm}
\usepackage{tcolorbox}
\usepackage{enumerate}
\usepackage{dsfont}
\usepackage{epic,eepic}
\usepackage{lastpage}

\usepackage{amsmath}
\usepackage[normalem]{ulem}

\SetKwComment{Comment}{$\triangleright$\ }{}
\SetSideCommentRight

\newtheorem{assumption}{Assumption}

\hypersetup{hidelinks}

\newcommand{\R}{\mathbb R}

\newcommand{\x}{\mathbf x}
\newcommand{\y}{\mathbf y}

\newcommand{\z}{\mathbf z}

\DeclareMathOperator{\dist}{dist}
\DeclareMathOperator*{\argmin}{arg\,min}

\makeatletter

\newcommand{\Rmnum}[1]{\expandafter\@slowromancap\romannumeral #1@}
\makeatother

\date{\today}

\title{Sharp Regularization Bounds for Simple Bilevel Optimization:
A Value Function Approach}
\author{\name Weizheng Song \email sw025@ie.cuhk.edu.hk \\
       \addr Department of Information Engineering \\
The Chinese University of Hong Kong \\
Hong Kong SAR, China
       \AND
       \name Xu Shi \email xshi22@m.fudan.edu.cn \\
       \addr School of Data Science, Fudan University, Shanghai, China
       \AND
       \name Rujun Jiang \email rjjiang@fudan.edu.cn \\
       \addr School of Data Science, Fudan University, Shanghai, China}

\jmlrheading{}{2026}{}{}{}{}{Weizheng Song and Xu Shi and Rujun Jiang}

\ShortHeadings{Regularization for Simple Bilevel Optimization}{Song, Shi, and Jiang}
\firstpageno{1}

\begin{document}

\maketitle

\begin{abstract}%
Regularization is widely used in composite simple bilevel optimization, but its efficiency depends critically on how the regularization parameter controls solution accuracy. Existing complexity bounds under a lower-level Hölderian error bound (HEB) are conservative and fail to recover the rates obtained without HEB. We address this issue through a value function analysis that quantifies how the regularization parameter controls the lower-level feasibility gap and the upper-level objective gap. Under HEB, these bounds have sharp exponents and identify an order-optimal choice of the regularization parameter. This analysis permits larger regularization parameters and reduces the cost of solving the regularized problem. Combined with accelerated proximal gradient, it yields improved iteration complexities for every Hölderian exponent greater than one, both for general convex upper-level objectives and for those with strongly convex smooth components. The analysis also yields complexity guarantees without HEB. As the Hölderian exponent tends to infinity, the complexity exponents approach those of the corresponding bounds without HEB. These are the best-known complexity bounds for regularization-based methods in simple bilevel optimization. We further extend the regularization-error analysis to nonconvex objectives through convex closure. Numerical experiments on convex instances support the predicted power laws for both lower-level and upper-level regularization errors.
\end{abstract}


\section{Introduction}
\label{sec:intro}
Simple Bilevel Optimization (SBO) is an optimization problem where we minimize a convex upper-level function $f(\x)$ over the optimal solution set of another convex lower-level function $g(\x)$. It has various applications, including dictionary learning \citep{beck2014first, jiang2023conditional}, lexicographic optimization \citep{kissel2020neural, gong2021bi}, and lifelong learning \citep{chaudhry2018efficient,jiang2023conditional}. Specifically, in this paper, we are interested in the following composite SBO:
\begin{equation*}
\begin{array}{lcl}
&\min\limits_{\x\in \R^n}&f(\x):=f_1(\x)+f_2(\x) \\
&\mathrm{s.t.}& \x \in \argmin\limits_{\z\in\R^n} g(\z):=g_1(\z)+g_2(\z),
\end{array}
\tag{SBO}\label{p:primal}
\end{equation*}
where $f_1,g_1\colon\R^n\to\R$ are convex and have Lipschitz continuous gradients with constants $L_{f_1}$ and $L_{g_1}$, respectively. The functions $f_2$ and $g_2$ are proper, closed, and convex functions. Throughout the paper, we assume that $S^g:=\argmin_{\x\in\R^n}g(\x)$ is nonempty, that $S^g\subseteq\operatorname{dom}(f)$, and that Problem~\eqref{p:primal} admits an optimal solution. The domain condition holds automatically when $\operatorname{dom}(f)=\R^n$. We work in the convex composite setting described above unless stated otherwise. Section~\ref{nonconvex sec} extends the analysis to nonconvex objectives. Problem \eqref{p:primal} can be viewed as a convex optimization problem with a single constraint $g(\x)-g^*\le 0$, where $g^* = \min_{\x} g(\x)$. Thus, an $(\epsilon,\epsilon)$-optimal solution $\widehat{\x}$ of Problem \eqref{p:primal} can be defined as
\begin{equation}
  \label{def:acc}
f(\widehat{\x}) - p^* \le \epsilon \quad \text{and} \quad g(\widehat{\x}) - g^* \le \epsilon,
\end{equation}
where $p^*$ is the optimal value of Problem \eqref{p:primal}. This metric, standard in the literature \citep{malitsky2017chambolle,yousefian2021bilevel,merchav2023convex,chen2024penalty,merchav2026dynamic,samadi2024achieving,zhang2024functionally,jiang2025near,shtern2026convergence,bot2026accelerating}, measures both sub-optimality and constraint violation.

A major difficulty in solving Problem \eqref{p:primal} is that the constraint lacks an explicit and tractable description, making algorithms like projected gradient methods hard to apply \citep{doron2023methodology,jiang2023conditional,cao2024accelerated}. A classical way to circumvent this difficulty is to solve the regularized problem
\begin{equation*}
\min\limits_{\x \in \R^n} g(\x)+\lambda f(\x),
\tag{$R_\lambda$}\label{penalty first}
\end{equation*}
where $\lambda>0$ may be fixed throughout the run \citep{samadi2024achieving,chen2024penalty} or updated across iterations \citep{solodov2007explicit,merchav2023convex,merchav2026dynamic,shtern2026convergence,bot2026accelerating}. We focus on fixed-parameter regularization and study its approximation accuracy and iteration complexity. For every $\lambda>0$, we assume that Problem~\eqref{penalty first} admits an optimal solution; we denote its solution set by $S_\lambda$ and a selected solution by $\x_\lambda^*$. We further assume that the proximal mapping of $\lambda f_2+g_2$ can be efficiently evaluated, as in prior work \citep{chen2024penalty, merchav2026dynamic,samadi2024achieving,shtern2026convergence,bot2026accelerating}.

Existing complexity bounds for regularization methods under a lower-level $\rho$-Hölderian error bound (HEB) are conservative for every $\rho>1$. They also worsen as $\rho$ increases.
By contrast, without an HEB, recent accelerated methods with vanishing regularization parameters attain a
$\tilde{\mathcal{O}}(\epsilon^{-1})$ complexity for obtaining an
$(\epsilon,\epsilon)$-optimal solution
\citep{merchav2026dynamic,shtern2026convergence,bot2026accelerating}.
Under weak sharp minima ($\rho=1$), \citet{samadi2024achieving} attain
$\mathcal{O}(\epsilon^{-1/2})$ under a fixed regularization parameter regime. \citet{chen2024penalty} generalize it to $\rho$-HEB with $\rho>1$, obtaining a complexity of
$\mathcal{O}(\epsilon^{-\rho/2})$ with a convex upper-level objective.
However, this bound worsens as $\rho$ increases: it diverges as
$\rho\to\infty$, rather than approaching the no-HEB bound.

\subsection{\texorpdfstring{Overview and Main Results}
{Overview and Main Results}}

We resolve this issue through a value-function analysis of the regularized
problem.
Previous regularization-error estimates lead to conservative parameter choices.
Our sharper bounds permit larger regularization parameters and improve the conditioning of the subproblems solved by the accelerated proximal gradient (APG) method \citep{nesterov2013gradient,beck2017first}.
The analysis proceeds in three steps.
First, we identify the negative regularization parameter as a subgradient of the value function and express the lower-level regularization error as its function-value residual.
Second, we bound subgradient magnitudes from below in terms of this residual.
Third, we combine these two relations to bound the regularization error in terms of the parameter. Our main contributions are summarized as follows.
 \begin{enumerate}
\item We establish explicit $\lambda$-dependent bounds on the lower-level feasibility and upper-level objective gaps of exact regularized solutions, both with and without a lower-level HEB.
\item We construct a matching worst-case example showing that the exponents in the HEB-dependent bounds cannot be improved in general.  For fixed regularity constants, this example and our upper bounds identify $\epsilon^{(\rho-1)/\rho}$ as the largest admissible order of the regularization parameter for guaranteeing lower-level accuracy $\epsilon$ over the corresponding problem class.
\item Under the stated composite and regularity conditions, combining these bounds with APG yields last-iterate complexities $\tilde{\mathcal{O}}(\epsilon^{-(2\rho-1)/(2\rho)})$ in the general convex case and $\tilde{\mathcal{O}}(\epsilon^{-(\rho-1)/(2\rho)})$ when the smooth component $f_1$ is strongly convex. For every $\rho>1$, these rates improve the corresponding guarantees of \citet{chen2024penalty}, up to logarithmic factors, and converge to the no-HEB rates $\tilde{\mathcal{O}}(\epsilon^{-1})$ and $\tilde{\mathcal{O}}(\epsilon^{-1/2})$, respectively, as $\rho\to\infty$. Table~\ref{tab:complexity_comparison} summarizes our results and compares them with prior work.
\item By replacing the value function with its convex closure, we extend the regularization-error bounds to \emph{nonconvex} objectives, both with and without \emph{local} HEB.


\end{enumerate}


\subsection{\texorpdfstring{Related Work}{Related Work}}
\label{sec:related_work}
Tikhonov-type regularization is a classical approach to SBO \citep{Tikhonov1977}. \citet{solodov2007explicit} established asymptotic convergence for a diminishing regularization parameter, and \citet{merchav2023convex} later derived explicit upper- and lower-level accuracy guarantees for the bi-subgradient (Bi-SG) method. Accelerated schemes with a parameter fixed during the run include R-APM under lower-level weak sharpness \citep{samadi2024achieving}, PB-APG under a general lower-level $\rho$-HEB \citep{chen2024penalty}, and R-VFISTA$_s$ for a composite upper-level objective with a strongly convex smooth component \citep{samadi2025iteratively}. Without a lower-level HEB, R-VFISTA$_s$ attains the same $\tilde{\mathcal{O}}(\epsilon^{-1/2})$ complexity as our strongly convex result. Their assumptions and parameter-selection rules differ, and Table~\ref{tab:complexity_comparison} records the bounds most directly comparable with ours.

\begin{table}[!t]
\centering
\caption{Iteration complexities for obtaining an $(\mathcal{O}(\epsilon),\mathcal{O}(\epsilon))$-optimal solution of Problem~\eqref{p:primal} by selected regularization-based methods with simultaneous finite-time guarantees.}
\label{tab:complexity_comparison}
{
\footnotesize
\setlength{\tabcolsep}{2pt}
\renewcommand{\arraystretch}{1.25}
\begin{tabularx}{\textwidth}{@{}>{\raggedright\arraybackslash}p{0.335\textwidth}>{\centering\arraybackslash}p{0.105\textwidth}>{\centering\arraybackslash}p{0.07\textwidth}>{\centering\arraybackslash}p{0.12\textwidth}>{\centering\arraybackslash}X>{\centering\arraybackslash}X@{}}
\toprule
\textbf{Method} & \textbf{Growth of $g$} & \textbf{$\lambda$ rule} & \textbf{Output} & \textbf{General convex} & \textbf{Strongly convex} \\
\midrule
FBi-PG \citep{merchav2026dynamic} & No HEB & varying & best-selected & $\tilde{\mathcal{O}}(\epsilon^{-1})$ & -- \\
IRE-APG \citep{shtern2026convergence} & No HEB & varying & ergodic avg. & $\tilde{\mathcal{O}}(\epsilon^{-1})$ & -- \\
Alg.~2 \citep{bot2026accelerating} & No HEB & varying & best-selected & $\tilde{\mathcal{O}}(\epsilon^{-1})$ & -- \\
\midrule
R-VFISTA$_s$ \citep{samadi2025iteratively} & No HEB & fixed & last iterate & -- & $\tilde{\mathcal{O}}(\epsilon^{-1/2})$ \\
\midrule
PB-APG \citep{chen2024penalty} & $\rho\geq1$ HEB & fixed & last iterate & $\mathcal{O}(\epsilon^{-\rho/2})$ & $\tilde{\mathcal{O}}(\epsilon^{-(\rho-1)/2})$ \\
\midrule
\textbf{This paper} & No HEB & fixed & last iterate & $\tilde{\mathcal{O}}(\epsilon^{-1})$ & $\tilde{\mathcal{O}}(\epsilon^{-1/2})$ \\
\textbf{This paper} & $\rho>1$ HEB & fixed & last iterate & $\tilde{\mathcal{O}}(\epsilon^{-\frac{2\rho-1}{2\rho}})$ & $\tilde{\mathcal{O}}(\epsilon^{-\frac{\rho-1}{2\rho}})$ \\
\bottomrule
\end{tabularx}
\vspace{2pt}

\begin{minipage}{\textwidth}
\footnotesize
\textit{Notes.} ``Fixed'' is per-run (possibly accuracy- or horizon-dependent). For our results, ``General convex'' assumes coercivity of $f$ and ``Strongly convex'' assumes strong convexity of $f_1$. Both require a structural domain decomposition. HEB rates assume $\rho>1$. See Appendix~\ref{weak app} for $\rho=1$.
\end{minipage}
}
\end{table}
\FloatBarrier

A complementary line of work updates the regularization parameter along the iterations. FBi-PG \citep{merchav2026dynamic}, IRE-APG \citep{shtern2026convergence}, and the accelerated diagonal method \citep{bot2026accelerating} establish simultaneous upper- and lower-level guarantees for weighted ergodic averages or best-selected points chosen from an ergodic average and the current iterate. With decaying regularization, these guarantees yield a $\tilde{\mathcal{O}}(\epsilon^{-1})$ complexity for an $(\epsilon,\epsilon)$-optimal solution. \citet{merchav2026dynamic} also analyze lower-level quadratic growth, while \citet{bot2026accelerating} derive refined little-$o$ rates under the Attouch--Czarnecki condition and under an HEB. The latter results describe asymptotic behavior rather than explicit global iteration complexity.

Beyond regularization, \citet{doron2023methodology} proposed the level-set method ITALEX, \citet{jiang2023conditional} developed the conditional-gradient method CG-BiO, and \citet{cao2024accelerated} later introduced an accelerated gradient method for smooth SBO. Another line of work reformulates SBO as a one-dimensional root-finding problem. Bisection- and Newton-type methods \citep{wang2024near,zhang2024functionally,jiang2025near} attain a near-optimal $\tilde{\mathcal{O}}(\epsilon^{-1/2})$ complexity under different smoothness and regularity assumptions. These approaches typically solve a constrained subproblem at each trial level and therefore differ from the single-loop regularization framework considered here in both algorithmic structure and oracle model.

\textit{Organization.} Section~\ref{approximation quality} develops the value-function analysis and sharp regularization bounds, and Section~\ref{main results} derives the resulting global iteration complexities. Section~\ref{nonconvex sec} extends the framework beyond convexity, Section~\ref{sec:experiments} examines the predicted power-law dependence on convex instances, and Section~\ref{conclusion} concludes the paper.

\textit{Notation.}
We use $\|\cdot\|$ for the Euclidean norm and
$\operatorname{dom}(h):=\{\x\mid h(\x)<+\infty\}$ for the effective
domain of an extended-valued function $h$. The lower-level and bilevel
optimal values are
$g^*:=\min_{\x}g(\x)$ and
$p^*:=\min_{\x\in S^g}f(\x)$, respectively. We assume that \(f\) attains its minimum over \(\operatorname{dom}(g)\), and write \(f^*:=\min_{\x\in\operatorname{dom}(g)}f(\x)\).
For the value function $v$ defined in~\eqref{def v}, we set
$v^*:=\min_{c\in\mathbb{R}}v(c)=g^*$.
For a nonempty closed set $C$, let
\[
\operatorname{dist}(\x,C):=\inf_{\y\in C}\|\x-\y\|,
\qquad
P_C(\x)\in\argmin_{\y\in C}\|\x-\y\|
\]
denote the distance to $C$ and a Euclidean projection onto $C$; the
projection is unique when $C$ is convex. We denote the indicator function
of $C$ by $\delta_C$. For a proper convex function $h$, $\partial h(\x)$
denotes its convex subdifferential. Whenever $\partial h(\x)\neq\emptyset$,
we write
\[
\partial^0h(\x):=\argmin_{\xi\in\partial h(\x)}\|\xi\|,
\qquad
\|\partial h(\x)\|:=\sup_{\xi\in\partial h(\x)}\|\xi\|.
\]

\section{\texorpdfstring{Value-Function Analysis of Regularization}{Value-Function Analysis of Regularization}}
\label{approximation quality}
This section develops a value-function analysis of the regularized problem. We first introduce the value function and its basic properties, then interpret the regularization parameter through its subdifferential geometry, and finally derive sharp regularization bounds for exact solutions of Problem~\eqref{penalty first}.

\subsection{\texorpdfstring{Value Function and Basic Properties}{Value Function and Basic Properties}}
\label{sec:prelim}
A central role in our analysis is played by the following constrained optimization problem
\begin{equation*}
\begin{array}{ll}
\min\limits_{\x\in \R^n} & g(\x) \\
\mathrm{s.t.} & f(\x) \leq c,
\end{array}
\tag{$R_c$}\label{p:Qc first}
\end{equation*}
For every $c\in[f^*,\infty)$, we assume that Problem~\eqref{p:Qc first} admits an optimal solution, denoted by $\x_c^*$. Define the value function of Problem \eqref{p:Qc first} as follows
\begin{equation}
\label{def v}
v(c) := \min_{\x} \{ g(\x) \mid f(\x) \leq c \}.
\end{equation}
The next lemma introduces some elementary facts about $v$.
\begin{lemma}[{\citealp[Section 3.1]{wang2024near}}]
\label{introduce v} 
The value function $v$ satisfies:
\begin{enumerate}[(i)]
\item $v$ is proper, convex, and $\mathrm{dom}(v) = [f^*,\infty)$.
\label{convexity}
\item $v(c)$ is non-increasing and $v(c) = g^*$ when $c \ge p^*$. \label{decreasing}
\item For $c > p^*$, $\partial v(c) = \{0\}$.\label{zero}
\end{enumerate}
\end{lemma}

\subsection{\texorpdfstring{Reinterpreting the Regularization Parameter}{Reinterpreting the Regularization Parameter}}
 
To connect the regularized problem~\eqref{penalty first}
with the constrained problem~\eqref{p:Qc first}, we first recall the relevant
Lagrange-multiplier characterization.
Following \citet[Proposition~6.1.5]{bertsekas1997nonlinear}, we call $\lambda\geq 0$ a \emph{Lagrange multiplier} for the constraint $f(\x) \leq c$ in Problem \eqref{p:Qc first} if 
\[ v(c) = \min_{\x} \{ g(\x) + \lambda (f(\x)-c) \}. \]
Here, $v(c)$ is the value function defined in~\eqref{def v},
and $S_{\lambda}$ denotes the optimal solution set of
Problem~\eqref{penalty first}. The following lemma shows that each
$\x_{\lambda}^*\in S_{\lambda}$ induces a level
$c_{\lambda}=f(\x_{\lambda}^*)$ for which $\lambda$ is a Lagrange multiplier
and $-\lambda\in\partial v(c_{\lambda})$.
The proof of Lemma~\ref{inverse} is provided in
Appendix~\ref{app:approximation quality}.
\begin{lemma}
\label{inverse}
Let $\lambda > 0$ and $\x_{\lambda}^* \in S_{\lambda}$, and define $c_{\lambda} := f(\x_{\lambda}^*)$. Then the following statements hold:
\begin{enumerate}[(i)]
\item \label{inverse 11}
$\x_{\lambda}^*$ is an optimal solution and $\lambda$ is a Lagrange multiplier of Problem \eqref{p:Qc first} with $c = c_{\lambda}$;
\item $-\lambda \in \partial v(c_{\lambda})$.
\label{inverse 2}
\end{enumerate}
\end{lemma}

Lemma~\ref{inverse}\eqref{inverse 11} establishes a connection between Problems \eqref{penalty first} and \eqref{p:Qc first}. Conceptually, it can be viewed as a reverse counterpart of classical Lagrange multiplier theory. While the classical theory transforms a fixed constrained problem \eqref{p:Qc first} into the regularized problem \eqref{penalty first}, our result starts with a regularization parameter $\lambda>0$ and the corresponding problem \eqref{penalty first}, and shows that there exists a constrained problem \eqref{p:Qc first}, with constraint level $c_\lambda=f(\x_\lambda^*)$, for which $\lambda$ is an optimal dual variable. Quantitatively, since $\x_\lambda^*$ is an optimal solution of Problem \eqref{p:Qc first} and $v(c_\lambda)$ is its optimal value, we have $g(\x_\lambda^*)=v(c_\lambda).$ This equality is crucial to our subsequent analysis.

More importantly, Lemma~\ref{inverse}\eqref{inverse 2} provides new insight into how the regularization parameter $\lambda$ affects the infeasibility bound $g(\x_\lambda^*)-g^*$. By Lemma~\ref{inverse}\eqref{inverse 11}, $v(c_\lambda)=g(\x_\lambda^*)$. Hence, bounding $g(\x_\lambda^*)-g^*$ in terms of $\lambda$ is equivalent to bounding $v(c_\lambda)-v^*$ in terms of $\lambda$. Lemma~\ref{inverse}\eqref{inverse 2} further shows that $-\lambda$ is exactly a subgradient of the value function $v$ at $c_\lambda$. Therefore, the problem reduces to controlling the value residual $v(c_\lambda)-v^*$ using the magnitude of a subgradient of $v$ at $c_\lambda$. This observation motivates our subsequent investigation of the subdifferential geometry of $v$, particularly whether the subgradient norm can control the function-value residual through an inequality such as the Kurdyka--\L{}ojasiewicz inequality, thereby establishing a relationship between $v(c_\lambda)-v^*$ and $\lambda$.

\subsection{\texorpdfstring{Subdifferential Geometry of the Value Function}{Subdifferential Geometry of the Value Function}}
\label{kl section}
We now investigate the subdifferential geometry of the value function $v$ defined in \eqref{def v}. We first state a standard regularity assumption on $f$.
\begin{assumption}
\label{ass:lipschitz}
The function $f$ is $M$-Lipschitz continuous.
\end{assumption}

Assumption~\ref{ass:lipschitz} is common in the simple bilevel literature
\citep{kaushik2021method,shen2023online,chen2024penalty}. The sharper
estimates below, however, require only a comparison between an optimal
solution of Problem~\eqref{p:Qc first} and its projection onto $S^g$.
Let $P_{S^g}(\x)$ denote the projection of $\x$ onto $S^g$. We isolate the
precise requirement in the following assumption.
\begin{assumption}[Projection Regularity]
\label{ass:projection-regularity}
There exists a constant $M>0$ such that, for every $c\in[f^*,p^*)$ and
every optimal solution $\x_c^*$ of Problem~\eqref{p:Qc first},
\begin{equation}
\label{eq:projection-regularity}
f(P_{S^g}(\x_c^*))-f(\x_c^*)
\le M\|P_{S^g}(\x_c^*)-\x_c^*\|.
\end{equation}
\end{assumption}
Assumption~\ref{ass:lipschitz} immediately implies
Assumption~\ref{ass:projection-regularity}. Section~\ref{main results}
shows that alternative coercivity and structural assumptions can also imply
Assumption~\ref{ass:projection-regularity}, thereby covering
non-Lipschitz objectives such as quadratic regularizers.

The following HEB assumption is introduced to facilitate sharper quantitative estimates. Unlike \citet{chen2024penalty}, whose analysis relies on the error bound condition, our principal results---such as Theorems~\ref{key}, \ref{strongly convex complexity:apg}, and \ref{convex complexity: apg}---can also be established without it.
\begin{assumption}
\label{init_ass}
The function \( g \) satisfies a global HEB, i.e., there exist constants \( \alpha > 0 \) and \( \rho > 1 \) such that
\begin{equation*}
\dist(\x, S^g)^{\rho} \le \alpha \, ( g(\x) - g^* ), \quad \forall \x \in \mathbb{R}^n,
\end{equation*}
where \( S^g \) denotes the set of global minimizers of \( g \).
\end{assumption}
HEB conditions are satisfied by a broad class of functions arising in practical optimization problems and are widely utilized in convergence analysis \citep{1997Error,bolte2017error,zhou2017,roulet2020sharpness,jiang2022holderian,chen2025errorbound}. A summary of common function classes satisfying such bounds can be found in the literature \citep{doron2023methodology,chen2024penalty}. The case $\rho=1$ requires a slightly different statement and corresponds to the exact-regularization (or exact-penalty) regime studied in prior work \citep{friedlander2008exact,chen2024penalty}. Appendix~\ref{weak app} treats this case and provides an alternative proof following the same line of analysis as our main argument.

The following lemma characterizes the growth of the
subdifferential of $v$. Under Assumptions~\ref{ass:projection-regularity}
and~\ref{init_ass}, this growth strengthens to the
Kurdyka--\L{}ojasiewicz (K\L{}) inequality
\citep{kurdyka1998gradients,bolte2007lojasiewicz}.
The proof of Lemma~\ref{kl} is provided in
Appendix~\ref{app:main-results-proofs}.
\begin{lemma}
\label{kl}
For all $c \in \mathrm{dom}(\partial v)$, we have
\begin{equation}
\label{kl-type}
(p^*-f^*)|\partial^0 v(c)| \ge v(c)-g^*,
\end{equation}
where, for any proper closed convex function $h:\mathbb{R}\to\overline{\mathbb{R}}$ and any $c\in\operatorname{dom}(\partial h)$,
$\partial^0 h(c):=\argmin_{\xi\in\partial h(c)}|\xi|$ denotes its minimum-norm subgradient at $c$.

Furthermore, if Assumptions~\ref{ass:projection-regularity}
and~\ref{init_ass} hold, then, for all
$c \in \mathrm{dom}(\partial v)$, we have
\begin{equation}
\label{value kl}
M \alpha^{\frac{1}{\rho}}|\partial^0 v(c)| \ge (v(c)-g^*)^{1-\frac{1}{\rho}}.
\end{equation}
\end{lemma}
Here, the minimum of $v$ is $g^*$, thus we see that \eqref{value kl} is exactly the K\L{} inequality. Intuitively, it gives a lower bound of the subdifferential in terms of the function value gap.  As $\rho\to\infty$, the exponent $1-1/\rho$ in \eqref{value kl} approaches one, matching the exponent in the bound~\eqref{kl-type} obtained without HEB.

\subsection{\texorpdfstring{Sharp Regularization Bounds}{Sharp Regularization Bounds}}
The following theorem combines Lemmas~\ref{inverse} and~\ref{kl} to quantify how the regularization parameter $\lambda$ controls the lower-level feasibility and upper-level optimality gaps of an exact solution $\x_{\lambda}^*$ to Problem~\eqref{penalty first}.
\begin{theorem}
\label{key}
For any $\lambda>0$, we have
\begin{equation}
\label{s3}
g(\x_{\lambda}^*) - g^* \le (p^*-f^*)\lambda,
\end{equation}
\begin{equation}
\label{s4}
f(\x_{\lambda}^*)-p^* \le 0.
\end{equation} 
Moreover, if Assumptions~\ref{ass:projection-regularity}
and~\ref{init_ass} hold, then we have
\begin{equation}
\label{s11}
g(\x_{\lambda}^*) - g^* \le (M \alpha^{\frac{1}{\rho}} \lambda)^{\frac{\rho}{\rho-1}},
\end{equation}
\begin{equation}
\label{s22}
- (M \alpha^{\frac{1}{\rho}})^{\frac{\rho}{\rho-1}} \lambda^{\frac{1}{\rho-1}} \leq f(\x_{\lambda}^*)-p^* \le 0.
\end{equation}
\end{theorem}
\begin{proof}Let $c_{\lambda}:=f(\x_{\lambda}^*)$. Lemma~\ref{inverse} gives
\[
v(c_{\lambda})=g(\x_{\lambda}^*)
\quad\text{and}\quad
-\lambda\in\partial v(c_{\lambda}).
\]
Since $\lambda>0$ and $\partial v(c)=\{0\}$ for $c>p^*$ by
Lemma~\ref{introduce v}\eqref{zero}, we must have $c_{\lambda}\le p^*$,
which proves \eqref{s4}. Moreover, because $\partial^0 v(c_{\lambda})$
is the minimum-norm subgradient of $v$ at $c_{\lambda}$, we have
$|\partial^0 v(c_{\lambda})|\le\lambda$. Thus, \eqref{kl-type} yields
\[
g(\x_{\lambda}^*)-g^*
=v(c_{\lambda})-g^*
\le (p^*-f^*)|\partial^0 v(c_{\lambda})|
\le (p^*-f^*)\lambda,
\]
which proves \eqref{s3}.

Now suppose that
Assumptions~\ref{ass:projection-regularity} and~\ref{init_ass} hold.
Applying \eqref{value kl} and again using
$|\partial^0 v(c_{\lambda})|\le\lambda$, we obtain
\[
g(\x_{\lambda}^*)-g^*
=v(c_{\lambda})-g^*
\le
\bigl(M\alpha^{1/\rho}|\partial^0 v(c_{\lambda})|\bigr)^{\rho/(\rho-1)}
\le
\bigl(M\alpha^{1/\rho}\lambda\bigr)^{\rho/(\rho-1)},
\]
which proves \eqref{s11}. If $c_\lambda=p^*$, then
\eqref{s22} follows immediately from \eqref{s4}. Otherwise,
$c_\lambda\in[f^*,p^*)$, and Lemma~\ref{inverse}\eqref{inverse 11} allows
us to apply \eqref{eq:projection-regularity} to $\x_\lambda^*$. Since
$P_{S^g}(\x_{\lambda}^*)\in S^g$,
the definition of $p^*$,
\eqref{eq:projection-regularity}, and the HEB for $g$ imply
\[
\begin{aligned}
p^*-f(\x_{\lambda}^*)
&\le f(P_{S^g}(\x_{\lambda}^*))-f(\x_{\lambda}^*) \\
&\le M\|P_{S^g}(\x_{\lambda}^*)-\x_{\lambda}^*\| \\
&\le M\alpha^{1/\rho}
\bigl(g(\x_{\lambda}^*)-g^*\bigr)^{1/\rho} \\
&\le
\bigl(M\alpha^{1/\rho}\bigr)^{\rho/(\rho-1)}
\lambda^{1/(\rho-1)},
\end{aligned}
\]
where the last inequality follows from \eqref{s11}. Together with
\eqref{s4}, this proves \eqref{s22}.\end{proof}

Theorem~\ref{key} quantifies how the regularization parameter $\lambda$
controls the approximation quality of the exact regularized solution
$\x_\lambda^*$, thereby guiding the choice of $\lambda$ in
Section~\ref{main results}. As $\lambda$ decreases, greater emphasis is
placed on the lower-level objective $g$, and hence the feasibility gap
$g(\x_\lambda^*)-g^*$ decreases. In the general convex setting,
\eqref{s3} gives a linear rate $\mathcal{O}(\lambda)$, whereas under the
$\rho$-HEB condition, \eqref{s11} improves this rate to
$\mathcal{O}(\lambda^{\rho/(\rho-1)})$. 
As $\rho\to\infty$, the exponent
$\rho/(\rho-1)$ approaches $1$, recovering the general convex rate. For
the upper-level objective, \eqref{s4} shows that
$f(\x_\lambda^*)\le p^*$, while \eqref{s22} further bounds how far below
$p^*$ it can fall. In particular, under the $\rho$-HEB condition,
$f(\x_\lambda^*)$ approaches $p^*$ from below at rate
$\mathcal{O}(\lambda^{1/(\rho-1)})$.
Unlike the HEB-based analysis of
\citet{chen2024penalty}, bounds~\eqref{s3} and~\eqref{s4}
hold even without HEB.

The following theorem establishes the worst-case sharpness
of the $\lambda$-exponents in the HEB bounds~\eqref{s11} and~\eqref{s22}
by constructing an instance where the lower-level feasibility gap and
the magnitude of the upper-level objective gap scale exactly as
$\lambda^{\rho/(\rho-1)}$ and $\lambda^{1/(\rho-1)}$, respectively.
Thus, neither exponent can be increased uniformly over the $\rho$-HEB class.

\begin{theorem}[Sharpness of the Regularization Bounds]
\label{sharp}
There exist functions $f$ and $g$ satisfying Assumption~\ref{ass:lipschitz} with an arbitrarily prescribed constant $M>0$ and Assumption~\ref{init_ass} with arbitrarily prescribed parameters $\rho>1$ and $\alpha>0$, respectively. For every $0<\lambda<1/(\alpha M)$, each $\x_\lambda^*\in S_\lambda$ satisfies
\begin{equation}
\label{sss1}
g(\x_{\lambda}^*) - g^* = C_0 \lambda^{\frac{\rho}{\rho-1}},
\end{equation}
\begin{equation}
\label{sss2}
f(\x_{\lambda}^*)-p^* = - C_1 \lambda^{\frac{1}{\rho-1}},
\end{equation}
where $C_0  = \frac{1}{\alpha}\left(\frac{M\alpha }{\rho}\right)^{\frac{\rho}{\rho-1}}$ and $C_1 = M\left(\frac{M\alpha }{\rho}\right)^{\frac{1}{\rho-1}}$.
\end{theorem}
\begin{proof}Consider $g(\x)=\frac{1}{\alpha}|\x|^\rho$ and
$f(\x)=M|\x-1|$ for $\x\in\R$. Then $g^*=0$ and $p^*=M$.
Since $g$ is strictly convex, $S_\lambda$ is a singleton. For
$\lambda<\frac{1}{\alpha M}$, its unique element is
\[
\x_\lambda^*
=\left(\frac{M\alpha\lambda}{\rho}\right)^{1/(\rho-1)}\in(0,1),
\]
as follows from the first-order optimality condition for
$g+\lambda f$. Consequently, we have
\[
g(\x_\lambda^*)-g^*
=\frac{1}{\alpha}
\left(\frac{M\alpha}{\rho}\right)^{\rho/(\rho-1)}
\lambda^{\rho/(\rho-1)}
=C_0\lambda^{\rho/(\rho-1)},
\]
\[
f(\x_\lambda^*)-p^*
=-M\left(\frac{M\alpha}{\rho}\right)^{1/(\rho-1)}
\lambda^{1/(\rho-1)}
=-C_1\lambda^{1/(\rho-1)},
\]
which proves \eqref{sss1} and \eqref{sss2}.\end{proof}

\begin{remark}
Theorem~\ref{sharp} shows that the exponents in Theorem~\ref{key} are optimal in the worst case: there exist instances matching the powers of $\lambda$ in both bounds, up to multiplicative constants. It does not, however, rule out the possibility that the bounds are loose for other instances. Nevertheless, the numerical results in Section~\ref{sec:experiments} support the predicted power-law behavior across the tested convex settings.
\end{remark}

 We next ask how large $\lambda$ can be while guaranteeing
lower-level accuracy $\epsilon$ for exact regularized minimizers.
Theorem~\ref{sharp} yields the following necessary upper bound.
\begin{corollary}[Order-Optimality of the Regularization Parameter]
\label{cor:lambda_barrier}

For the class of problems satisfying
Assumption~\ref{ass:projection-regularity} with a fixed constant $M>0$
and Assumption~\ref{init_ass} with fixed parameters $\rho>1$ and $\alpha>0$,
let $\lambda=\lambda(\epsilon)>0$ be a parameter-choice rule
used for all problems in this class. Suppose that it guarantees
$g(\x_\lambda^*)-g^*\le\epsilon$ for every exact regularized
minimizer of every problem in the class, for all sufficiently
small $\epsilon>0$.
Then
\[
\lambda(\epsilon)\le C\epsilon^{(\rho-1)/\rho}
\]
for all sufficiently small $\epsilon>0$, where $C>0$
depends only on $\rho$, $M$, and $\alpha$.

\end{corollary}
\begin{proof}
Fix the instance in Theorem~\ref{sharp} with the prescribed
constants $M$ and $\alpha$, and set
$q:=\rho/(\rho-1)$ and $\lambda_0:=1/(2\alpha M)$. Since
$0<\lambda_0<1/(\alpha M)$, \eqref{sss1} gives
\[
g(\x_{\lambda_0}^*)-g^*
=C_0\lambda_0^q=\frac{1}{\alpha}(2\rho)^{-q}>0.
\]
The lower-level objective value at a regularized minimizer is
nondecreasing in $\lambda$. Indeed, for $0<\lambda_1<\lambda_2$,
optimality of $\x_{\lambda_1}^*$ and $\x_{\lambda_2}^*$ gives
\[
\begin{aligned}
g(\x_{\lambda_1}^*)+\lambda_1 f(\x_{\lambda_1}^*)
&\le g(\x_{\lambda_2}^*)+\lambda_1 f(\x_{\lambda_2}^*),\\
g(\x_{\lambda_2}^*)+\lambda_2 f(\x_{\lambda_2}^*)
&\le g(\x_{\lambda_1}^*)+\lambda_2 f(\x_{\lambda_1}^*).
\end{aligned}
\]
These inequalities imply
$f(\x_{\lambda_2}^*)\le f(\x_{\lambda_1}^*)$ and hence
$g(\x_{\lambda_2}^*)\ge g(\x_{\lambda_1}^*)$. Thus, for the chosen
instance, every $\lambda\ge\lambda_0$ has
$g(\x_\lambda^*)-g^*\ge\frac{1}{\alpha}(2\rho)^{-q}$. Because the proposed rule is valid
over the class with the fixed constants $\rho$, $M$, and $\alpha$, it must be valid on this instance.
For all sufficiently small $\epsilon<\alpha^{-1}(2\rho)^{-q}$, we therefore have
$\lambda(\epsilon)<\lambda_0$, so \eqref{sss1} of Theorem~\ref{sharp} applies:
\[
C_0\lambda(\epsilon)^q
=g(\x_{\lambda(\epsilon)}^*)-g^*
\le\epsilon.
\]

Since $C_0=\alpha^{-1}(M\alpha/\rho)^q$, it follows that
\[
\lambda(\epsilon)\le C_0^{-1/q}\epsilon^{1/q}
=\frac{\rho}{M\alpha^{1/\rho}}\epsilon^{(\rho-1)/\rho}.
\]

\end{proof}

Consequently, in terms of guaranteeing the desired accuracy over the class with fixed $\rho$, $M$, and $\alpha$, the parameter order $\epsilon^{(\rho-1)/\rho}$ is ``order-optimal'': any choice of $\lambda(\epsilon)$ that is asymptotically larger than $\epsilon^{(\rho-1)/\rho}$ will violate the desired accuracy for sufficiently small $\epsilon$. For example, for any $p<(\rho-1)/\rho$, if $\lambda(\epsilon) = \epsilon^p$, then it will violate the desired accuracy. On the other hand, from \eqref{s11} in Theorem~\ref{key}, we see that the choice $\lambda(\epsilon)=c\epsilon^{(\rho-1)/\rho}$ is sufficient to guarantee the desired accuracy for any fixed $0<c\le (M\alpha^{1/\rho})^{-1}$. Thus, $(\rho-1)/\rho$ is the best possible exponent on $\epsilon$ for $\lambda(\epsilon)$ in terms of guaranteeing the desired accuracy. In the next section, we further show that choosing
$\lambda = \epsilon^{(\rho-1)/\rho}$ also suffices to ensure an
$(\mathcal{O}(\epsilon),\mathcal{O}(\epsilon))$-optimal solution to
Problem~\eqref{p:primal} even when we consider the inexactness for solving the regularized problem \eqref{penalty first}, with the constants in $\mathcal{O}(\epsilon)$ allowed to depend on the problem instance.

\section{Global Iteration Complexity for SBO}
\label{main results}

We first show that Assumption~\ref{ass:projection-regularity} follows from
coercivity and a structural decomposition of the objectives, allowing the
analysis to cover important non-Lipschitz models.
We then transfer the exact bounds to approximate regularized solutions and
combine the resulting accuracy guarantees with the convergence rate of the
APG method.

Although Assumption~\ref{ass:lipschitz} implies
Assumption~\ref{ass:projection-regularity}, it excludes upper-level
objectives with a strongly convex smooth component, such as
$f(\x)=\tfrac{1}{2}\|\x\|^2$. We therefore use the
following alternative coercivity condition, which also appears in the simple
bilevel literature \citep[Assumption~2]{merchav2023convex}.
\begin{assumption}
\label{ass:coer}
The function $f$ is coercive, i.e., $f(\x)\to\infty$ as $\|\x\|\to\infty$.
\end{assumption}

Coercivity bounds the relevant level sets of $f$. To establish
Assumption~\ref{ass:projection-regularity} for extended-valued composite
objectives and support the subsequent complexity analysis, we also impose
the following domain decomposition.
\begin{assumption}
\label{a6}
The functions $f$ and $g$ satisfy:
\begin{enumerate}[(i)]
\item $f = \phi_f + \delta_{C_f}$, where $\phi_f$ is a convex function with $\mathrm{dom}(\phi_f) = \mathbb{R}^n$ and $\delta_{C_f}$ is the indicator function of the closed convex set $C_f$.
\item $g = \phi_g + \delta_{C_g}$, where $\phi_g$ is a convex function with $\mathrm{dom}(\phi_g) = \mathbb{R}^n$ and $\delta_{C_g}$ is the indicator function of the closed convex set $C_g$.
\end{enumerate}
\end{assumption}

Assumption~\ref{a6} separates each objective into a finite-valued convex
component and the indicator of a closed convex set, so the indicator term
captures all domain constraints. This structure covers many standard models.
For example, \citet[Section~5.2]{merchav2023convex} consider the unconstrained
case $C_f=C_g=\mathbb{R}^n$, with
\[
f(\x)=\phi_f(\x)
=\|\x\|_1+0.05\|\x\|_2^2,
\qquad
g(\x)=\phi_g(\x)
=\tfrac{1}{2}\|A\x-b\|_2^2.
\]
The model presented by \citet[Example~A.2]{chen2024penalty} also has this form:
\[
\begin{aligned}
f(\x)=\phi_f(\x)
&=\tfrac{\tau}{2}\|\x\|_2^2+\|\x\|_1,
&
\phi_g(\x)
&=\tfrac{1}{2m}\|A\x-b\|_2^2,\\
C_f&=\mathbb{R}^n,
&
C_g&=\{\x\mid\|\x\|_1\le R\}.
\end{aligned}
\]

The domain decomposition in Assumption~\ref{a6} is distinct from the
smoothness splitting $f=f_1+f_2$: the former isolates the constraint set,
whereas the latter separates the Lipschitz-smooth and closed convex
components. The two decompositions can be imposed simultaneously. For
example, $f(\x)=\|\x\|_2^2+\|\x\|_1+\delta_{\|\x\|_2\le 1}$ admits
\[
\begin{aligned}
f_1&=\|\x\|_2^2,
& f_2&=\|\x\|_1+\delta_{\|\x\|_2\le 1},\quad\text{ and }\quad
\phi_f&=\|\x\|_2^2+\|\x\|_1,\ 
& \delta_{C_f}&=\delta_{\|\x\|_2\le 1}.
\end{aligned}
\]
The same observation applies to $g$.

The next lemma verifies
Assumption~\ref{ass:projection-regularity} under
Assumptions~\ref{ass:coer} and~\ref{a6}.
\begin{lemma}[Projection Regularity under Coercivity]
\label{lem:coercive-projection}
Suppose Assumptions~\ref{ass:coer} and~\ref{a6} hold.
Define
\begin{equation}
\label{def:M}
M:=1+
\sup_{\substack{c\in{[f^*,p^*]}\\
\x\in\argmin\{g(\z)\mid f(\z)\le c\}}}
\|\partial\phi_f(P_{S^g}(\x))\|.
\end{equation}
Then $1\le M<\infty$, and
Assumption~\ref{ass:projection-regularity} holds with this
constant. In particular, $M$ is independent of $\lambda$.
\end{lemma}
\begin{proof}Every optimal solution $\x_c^*$ under consideration belongs to the bounded
sublevel set $\{\x\mid f(\x)\le p^*\}$, because
$f(\x_c^*){\le c \le p^*}$ and $f$ is coercive. Their projections onto $S^g$
are also bounded by nonexpansiveness. Since $\phi_f$ is finite-valued on
$\mathbb{R}^n$, Lemma~\ref{app a3} in
Appendix~\ref{convex analysis} implies that $M<\infty$.

Moreover, feasibility gives $\x_c^*\in C_f$, while
$P_{S^g}(\x_c^*)\in S^g\subseteq\operatorname{dom}(f)=C_f$. For any
$\xi_c\in\partial\phi_f(P_{S^g}(\x_c^*))$, convexity of $\phi_f$ yields
\[
\begin{aligned}
f(P_{S^g}(\x_c^*))-f(\x_c^*)
&=\phi_f(P_{S^g}(\x_c^*))-\phi_f(\x_c^*)\le \langle\xi_c,P_{S^g}(\x_c^*)-\x_c^*\rangle\le M\|P_{S^g}(\x_c^*)-\x_c^*\|,
\end{aligned}
\]
which establishes
Assumption~\ref{ass:projection-regularity}.\end{proof}

Lemma~\ref{lem:coercive-projection} allows us to apply
Theorem~\ref{key} under Assumptions~\ref{ass:coer} and~\ref{a6}. Thus,
\eqref{s3} and~\eqref{s4} hold as before, and Assumption~\ref{init_ass}
additionally yields \eqref{s11} and~\eqref{s22} with $M$ defined in
\eqref{def:M}. We now turn to iteration complexity, distinguishing between
the strongly convex and general convex cases.
\subsection{\texorpdfstring{Complexity under Upper-Level Strong Convexity}{Complexity under Upper-Level Strong Convexity}}
\label{sec:strong convex}
We first consider the case where the smooth component \( f_1 \) is strongly convex, which implies coercivity of $f$ and hence Assumption~\ref{ass:coer}. The general convex case, in which strong convexity of $f_1$ is not assumed, is considered in Subsection \ref{sec:convex}.
\begin{assumption}
\label{a7}
The function $f_1$ is $\mu$-strongly convex.
\end{assumption}

Since Problem \eqref{penalty first} does not admit a closed-form solution in general, we consider an approximate solution $\widehat{\x}_{\lambda}\in C_f\cap C_g$ satisfying
\begin{equation}
\label{equ:widehatx}
\|\widehat{\x}_{\lambda}-\x_{\lambda}^*\| \le \epsilon.
\end{equation}
We first establish uniform bounds on the subgradients of the finite-valued convex components $\phi_f$ and $\phi_g$ from Assumption~\ref{a6} near the regularized solutions.
The proof of Lemma~\ref{lem:xlambda} is provided in
Appendix~\ref{app:main-results-proofs}.
\begin{lemma}
\label{lem:xlambda}
Suppose that Assumptions~\ref{a6} and~\ref{a7} hold. Then we have
\begin{equation}
\label{l_fg}
\begin{aligned}
l_f := \sup_{\lambda>0,\; 0<\epsilon\le 1,\; \|\widehat{\x}_{\lambda}-\x_{\lambda}^*\|\le\epsilon} \|\partial \phi_f(\widehat{\x}_{\lambda})\| < \infty, 
\\
l_g := \sup_{\lambda>0,\; 0<\epsilon\le 1,\; \|\widehat{\x}_{\lambda}-\x_{\lambda}^*\|\le\epsilon} \|\partial \phi_g(\widehat{\x}_{\lambda})\|< \infty.
\end{aligned}
\end{equation}
\end{lemma}
Intuitively, this lemma shows that $\phi_f$ and $\phi_g$ have uniformly bounded subgradients on the union of closed unit neighborhoods $\bigcup_{\lambda>0}\overline B(\x_\lambda^*,1)$.

Under the assumption of upper-level strong convexity, the next lemma shows that $\widehat{\x}_{\lambda}$ with properly chosen $\lambda$ is also an $(\mathcal{O}(\epsilon),\mathcal{O}(\epsilon))$ solution of Problem \eqref{p:primal}. Note that the preceding lemma ensures that the constants hidden within the $\mathcal{O}$ notation are independent of both $\lambda$ and $\epsilon$.
The proof of Lemma~\ref{strongly convex complexity} is
provided in Appendix~\ref{app:main-results-proofs}.
\begin{lemma}
\label{strongly convex complexity}

Suppose that Assumptions~\ref{a6} and~\ref{a7} hold. Let
$\epsilon\in(0,1]$. Let $l_f$ and $l_g$ be defined in~\eqref{l_fg}.
If $\lambda:=\epsilon$ and $\widehat{\x}_{\lambda}$ satisfies
\eqref{equ:widehatx}, then $\widehat{\x}_{\lambda}$ is an
$(l_f\epsilon,(l_g+p^*-f^*)\epsilon)$-optimal solution of
Problem~\eqref{p:primal}.

If Assumption~\ref{init_ass} also holds, then the alternative choice
$\lambda:=\epsilon^{1-1/\rho}$ ensures that any
$\widehat{\x}_{\lambda}$ satisfying \eqref{equ:widehatx} is an
$(l_f\epsilon,(l_g+(M\alpha^{1/\rho})^{\rho/(\rho-1)})\epsilon)$-optimal
solution of Problem~\eqref{p:primal}, where $M$ is defined
in~\eqref{def:M}.

\end{lemma}
The following argument sketches the main idea. The distance bound~\eqref{equ:widehatx}, together with the local Lipschitz bounds in Lemma~\ref{lem:xlambda}\eqref{l_fg}, yields the function-value estimates:
\[
f(\widehat{\mathbf{x}}_\lambda) - f(\mathbf{x}_\lambda^*) = \mathcal{O}(\epsilon)
\qquad\text{and}\qquad
g(\widehat{\mathbf{x}}_\lambda) - g(\mathbf{x}_\lambda^*) = \mathcal{O}(\epsilon).
\]
Combining the above function-value estimates with the optimality guarantee provided by Theorem~\ref{key}, applied at the selected $\lambda$, yields the claimed optimality guarantee for $\widehat{\mathbf{x}}_\lambda$.

Lemma \ref{strongly convex complexity} shows that an inexact solution within $\epsilon$-distance of the optimal solution of \eqref{penalty first} is an $(\mathcal{O}(\epsilon),\mathcal{O}(\epsilon))$-solution. However, ways to obtain such a solution remain to be determined. We propose to invoke the APG method \citep{nesterov2013gradient,beck2017first} to solve Problem \eqref{penalty first} in order to obtain $\widehat{\x}_{\lambda}$ satisfying $\widehat{\x}_{\lambda}\in C_f\cap C_g$ and \eqref{equ:widehatx}. The following theorem gives the resulting APG iteration complexity. The APG proximal update clearly returns a point in $C_f\cap C_g$ (else the value of $f$ or $g$ will be infinite), so this finite-domain condition is automatically satisfied. Recall that $L_{f_{1}}$, $L_{g_1}$ are the smoothness constants of $f_1$ and $g_1$. 
\begin{theorem}[Strongly Convex Case]
\label{strongly convex complexity:apg}
Suppose Assumptions~\ref{a6} and~\ref{a7} hold. Let $\epsilon \in (0,1]$ and set $\lambda = \epsilon$. 
Then the APG method takes
\[
\; \mathcal{O}\!\left(
\sqrt{\frac{L_{g_1}}{\mu}}\, \epsilon^{-1/2} \, \log(1/\epsilon)
\;+\;
\sqrt{\frac{L_{f_1}}{\mu}}\, \log(1/\epsilon)
\right)
\]
iterations to achieve an $\bigl(l_f \epsilon,\; (l_g + p^* - f^*)\epsilon \bigr)$-optimal solution to Problem~\eqref{p:primal},
where the constants $l_f$ and $l_g$ are defined in~\eqref{l_fg}.

Moreover, assuming in addition that Assumption~\ref{init_ass} holds, let $\epsilon \in (0,1]$ and set the regularization parameter as $\lambda := \epsilon^{\,1 - 1/\rho}$. Then the APG method takes
\[
\; \mathcal{O}\!\left(
\sqrt{\frac{L_{g_1}}{\mu}}\, \epsilon^{-\frac{\rho-1}{2\rho}} \log(1/\epsilon)
\;+\;
\sqrt{\frac{L_{f_1}}{\mu}}\, \log(1/\epsilon)
\right)
\]
iterations to achieve an 
$\bigl(l_f \epsilon,\; \bigl(l_g + (M\alpha^{1/\rho})^{\frac{\rho}{\rho-1}}\bigr)\epsilon \bigr)$-optimal solution 
to Problem~\eqref{p:primal}, where the constant $M$ is defined in~\eqref{def:M}.
\end{theorem}

\begin{proof}
We first bound the factor $A_h$ of Lemma~\ref{prop:apg} uniformly over $\lambda$. Fix $\x_0\in\operatorname{dom}(f)\cap\operatorname{dom}(g)$,
independent of $\lambda$ and $\epsilon$, and set
$h_\lambda:=g+\lambda f$. Such a point exists because
$S^g\subseteq\operatorname{dom}(f)$. For $0<\lambda\le1$,
\[
h_\lambda(\x_0)-h_\lambda(\x_\lambda^*)
\le g(\x_0)-g^*+\lambda(f(\x_0)-f^*)
\le g(\x_0)-g^*+f(\x_0)-f^*.
\]
Moreover, $f(\x_\lambda^*)\le p^*$ by
Theorem~\ref{key}\eqref{s4}. Coercivity of $f$ therefore bounds
$\|\x_0-\x_\lambda^*\|$ uniformly. Since the strong convexity
parameter is $\mu_\lambda=\lambda\mu\le\mu$, the prefactor
$A_{h_\lambda}$ in Lemma~\ref{prop:apg} is bounded independently of
$\lambda$ and $\epsilon$. The lemma thus gives
\[
\mathcal{O}\!\left(\sqrt{\kappa}
\log\!\left(e+\frac{A}{\lambda\mu\epsilon^2}\right)\right)
\]
iterations for a constant $A$ independent of $\lambda$ and
$\epsilon$. For either choice $\lambda=\epsilon$ or
$\lambda=\epsilon^{1-1/\rho}$, the logarithm is upper-bounded by
$\mathcal{O}(\log(e/\epsilon))$ for $\epsilon$ below a constant threshold.

It remains to compute the condition number $\kappa$. The Lipschitz smoothness constant is $L_{g_1}+\lambda L_{f_1}$ and the strong convexity parameter is $\lambda \mu$, so $\kappa = \frac{L_{g_1}}{\lambda \mu}+\frac{L_{f_1}}{\mu}$. Under Assumptions~\ref{a6} and~\ref{a7} with $\lambda = \epsilon$, we have $\kappa = \frac{L_{g_1}}{\epsilon \mu}+\frac{L_{f_1}}{\mu}$, and hence the complexity is $\tilde{\mathcal{O}}\!\bigl(\sqrt{L_{g_1}/\mu}\,\epsilon^{-1/2} + \sqrt{L_{f_1}/\mu}\bigr)$. Under Assumption~\ref{init_ass} with $\lambda=\epsilon^{1-1/\rho}$, $\kappa$ becomes
$\frac{L_{g_1}}{\mu}\epsilon^{-(\rho-1)/\rho} + \frac{L_{f_1}}{\mu}$,
and the complexity is
$
\tilde{\mathcal{O}}\!\bigl(\sqrt{L_{g_1}/\mu}\,\epsilon^{-(\rho-1)/(2\rho)} + \sqrt{L_{f_1}/\mu}\bigr).
$
The claimed approximate optimality guarantees follow from
Lemma~\ref{strongly convex complexity}.\end{proof}

The resulting $\tilde{\mathcal{O}}(\epsilon^{-1/2})$ iteration complexity matches that of R-VFISTA$_s$ \citep{samadi2025iteratively}, without requiring a lower-level growth assumption. Under a $\rho$-HEB with $\rho>1$, our result improves upon the following iteration-complexity bound from \citet{chen2024penalty}:
\[\mathcal{O}\left(\sqrt{\frac{L_{f_1}}{\mu}} \log(1/\epsilon) 
+ \sqrt{l_{f,S^g}^{\rho} L_{g_1}}\epsilon^{-\frac{\rho-1}{2}} \log(1/\epsilon) \right),\]
 where
\begin{equation}\label{eq:subgradient-bound-Sg}
l_{f,S^g}:=\sup\{\|\xi\|:\x\in S^g,\ \xi\in\partial f(\x)\}<\infty
\end{equation}
is the uniform subgradient bound assumed in \citet[Assumption~2.1]{chen2024penalty}. Our bound reduces the exponent on $\epsilon$ from $(\rho-1)/2$ to $(\rho-1)/(2\rho)$, which is strictly smaller for every $\rho>1$. In particular, the exponent $(\rho-1)/2$ in the bound of \citet{chen2024penalty} grows without bound as $\rho\to\infty$, whereas our complexity remains bounded by $\tilde{\mathcal{O}}(\epsilon^{-1/2})$. This improvement stems from the tight analysis in Theorem~\ref{key}, which permits the largest admissible choice of $\lambda$ in Problem~\eqref{penalty first} while still guaranteeing recovery of an $(\mathcal{O}(\epsilon), \mathcal{O}(\epsilon))$-optimal solution. The resulting larger $\lambda$ improves the conditioning of the regularized problem and thereby reduces the iteration complexity of solving it. Moreover, unlike \citet{chen2024penalty}, our analysis also applies when $g$ does not satisfy an HEB.

\subsection{\texorpdfstring{Complexity under Upper-Level Convexity}{Complexity under Upper-Level Convexity}}
\label{sec:convex}
Now, we consider the general convex case, where \( f \) is convex and satisfies Assumption \ref{ass:coer}, but strong convexity of $f_1$ is not assumed. Our analysis strategy is to introduce a perturbation term on \( f \) so that we reduce the problem to the strongly convex case analyzed in Subsection \ref{sec:strong convex}. Define the $\epsilon$-strongly convex perturbation
\[
f^{\epsilon}(\x) := f(\x) + \frac{\epsilon}{2}\|\x\|^2.
\]
The perturbed version of Problem \eqref{p:primal} is
\begin{equation}
\label{p^f pert}
\begin{array}{lcl}
&\min\limits_{\x\in\R^n} & f^{\epsilon}(\x) \\
&\mathrm{s.t.} & \x \in \argmin\limits_{\z\in\R^n} g(\z).
\end{array}
\end{equation}
Let $p^*_{\epsilon}$ denote the optimal value of Problem~\eqref{p^f pert}.
Additionally, given $\lambda>0$, let $\x_{\lambda,\epsilon}^*$ be an optimal solution of the following regularized problem
\begin{equation*}
\min\limits_{\x \in \R^n} g(\x)+\lambda f^{\epsilon}(\x).
\tag{$R_{\lambda}^{\epsilon}$}\label{penalty first pert}
\end{equation*}
Similarly, consider the following problem:
\begin{equation*}
\begin{array}{lcl}
&\min\limits_{\x\in \R^n}&g(\x)\\
&\mathrm{s.t.}& f^{\epsilon}(\x) \le c.   
\end{array}
\tag{$R_c^{\epsilon}$}\label{Pce}
\end{equation*}
Let $v^{\epsilon}$ denote the value function of Problem \eqref{Pce}, and, for each $c\in\operatorname{dom}(v^{\epsilon})$, let $\x_c^{\epsilon}$ be an optimal solution of Problem \eqref{Pce}. Define the minimal value of $f^\epsilon$ over the domain of $g$ as
\[
f_{\epsilon}^*:=
\min_{\x\in\operatorname{dom}(g)}f^{\epsilon}(\x).
\]
Under Assumptions~\ref{ass:coer} and~\ref{a6}, this minimum is finite and attained since $\operatorname{dom}(g)=C_g$ is closed and $f^{\epsilon}$ is closed and coercive. Consequently, we have
$\operatorname{dom}(v^{\epsilon})=[f_{\epsilon}^*,\infty).$

As in the strongly convex case, our goal is to show that an approximate solution $\widehat{\x}_{\lambda,\epsilon}\in C_f\cap C_g$ of Problem \eqref{penalty first pert} satisfying
\begin{equation}
\label{equ:widehatx convex}
\|\widehat{\x}_{\lambda,\epsilon}-\x_{\lambda,\epsilon}^*\| \le \epsilon,
\end{equation}
is an 
$(\mathcal{O}(\epsilon), \mathcal{O}(\epsilon))$-optimal solution of Problem \eqref{p:primal} for properly chosen $\lambda$.
The following lemma establishes uniform bounds analogous to those
in Lemma~\ref{lem:xlambda}. Its proof is provided in
Appendix~\ref{app:main-results-proofs}.
\begin{lemma}
\label{3 bund}
Suppose that Assumptions~\ref{ass:coer} and~\ref{a6} hold. Then we have
\begin{equation}
\label{defs_combined}
\begin{aligned}
D
&:= \sup_{\lambda>0,\;0<\epsilon\le1}
\|\x_{\lambda,\epsilon}^*\| < \infty,\\
l_f^1
&:= \sup_{\substack{\lambda>0,\;0<\epsilon\le1\\
\|\widehat{\x}_{\lambda,\epsilon}
-\x_{\lambda,\epsilon}^*\|\le\epsilon}}
\|\partial\phi_f
(\widehat{\x}_{\lambda,\epsilon})\| < \infty,\\
l_g^1
&:= \sup_{\substack{\lambda>0,\;0<\epsilon\le1\\
\|\widehat{\x}_{\lambda,\epsilon}
-\x_{\lambda,\epsilon}^*\|\le\epsilon}}
\|\partial\phi_g
(\widehat{\x}_{\lambda,\epsilon})\| < \infty.
\end{aligned}
\end{equation}
\end{lemma}

Let
\[
\phi_f^{\epsilon}(\mathbf{x}) := \phi_f(\mathbf{x}) + \frac{\epsilon \|\mathbf{x}\|^2}{2}.
\]
Following the definition of $M$ in~\eqref{def:M}, define the corresponding perturbed constant
\[
M_{\epsilon}:=1+
\sup_{\substack{c\in{[f_{\epsilon}^*,p_{\epsilon}^*]}\\
\x\in\argmin\{g(\z)\mid f^{\epsilon}(\z)\le c\}}}
\|\partial\phi_f^{\epsilon}(P_{S^g}(\x))\|.
\]

As in the proof of Lemma~\ref{strongly convex complexity}, we apply Theorem~\ref{key} with $f$ and $f^*$ replaced by $f^{\epsilon}$ and $f_{\epsilon}^*$, respectively. The bounds~\eqref{s3} and~\eqref{s11} then hold with $p^*-f^*$ and $M$ replaced by $p_{\epsilon}^*-f_{\epsilon}^*$ and $M_{\epsilon}$, respectively. The following lemma shows that these modified constants are uniformly bounded in $\epsilon$.
The proof of Lemma~\ref{uni lower} is provided in
Appendix~\ref{app:main-results-proofs}.
\begin{lemma}
\label{uni lower}
Suppose that Assumptions~\ref{ass:coer} and~\ref{a6} hold. Then, 
we have
\begin{equation}
\label{upp bund0}
r_0 := \sup_{\epsilon \in (0,1]} \{p_\epsilon^* - f_{\epsilon}^* \} < \infty,
\end{equation}
and if Assumption~\ref{init_ass} further holds, we have
\begin{equation}
\label{upp bund}
r_1 := \sup_{0<\epsilon \le 1}M_{\epsilon} \alpha^{\frac{1}{\rho}}  < \infty.
\end{equation}
\end{lemma}

We are now ready to prove that the approximate solution $\widehat{\x}_{\lambda,\epsilon}$ is an $(\mathcal{O}(\epsilon),\mathcal{O}(\epsilon))$-optimal solution of Problem \eqref{p:primal} for suitable $\lambda$. 
The proof of Lemma~\ref{thm:convex complexity} is provided
in Appendix~\ref{app:main-results-proofs}.
\begin{lemma}
\label{thm:convex complexity}
Suppose that Assumptions~\ref{ass:coer} and~\ref{a6} hold. For any error tolerance $0 < \epsilon \le 1$, set $\lambda = \epsilon$. If $\widehat{\x}_{\lambda,\epsilon}$ satisfies \eqref{equ:widehatx convex}, then $\widehat{\x}_{\lambda,\epsilon}$ is a
\[
\left(\left(l_f^1+\frac{\|\x^*\|^2}{2}\right)\epsilon+(1+D)\epsilon^2,\;
(l_g^1+r_0)\epsilon\right)
\]
-optimal solution of Problem \eqref{p:primal}, where $D$, $l_f^1$, $l_g^1$ and $r_0$ are defined in \eqref{defs_combined} and \eqref{upp bund0}, respectively.

Suppose in addition that Assumption~\ref{init_ass} holds, and set
$\lambda = \epsilon^{1-1/\rho}$. If $\widehat{\x}_{\lambda,\epsilon}$ satisfies \eqref{equ:widehatx convex}, then 
$\widehat{\x}_{\lambda,\epsilon}$ is an
\[
\left(\left(l_f^1+\frac{\|\x^*\|^2}{2}\right)\epsilon+(1+D)\epsilon^2,\;
\left(l_g^1+r_1^{\frac{\rho}{\rho-1}}\right)\epsilon\right)
\]
-optimal solution of Problem \eqref{p:primal}, where $r_1$ is defined in \eqref{upp bund}.
\end{lemma}

Lemma \ref{thm:convex complexity} shows that an inexact solution within $\epsilon$-distance of the optimal solution of the perturbed problem \eqref{penalty first pert} is an $(\mathcal{O}(\epsilon),\mathcal{O}(\epsilon))$-solution. Similarly, we propose to invoke the APG method  to solve Problem \eqref{penalty first pert} in order to obtain $\widehat{\x}_{\lambda,\epsilon}$ satisfying \eqref{equ:widehatx convex}. We have the following complexity results for convex $f$.

\begin{theorem}[General Convex Case]
\label{convex complexity: apg}
Suppose Assumptions~\ref{ass:coer} and~\ref{a6} hold. Let $\epsilon \in (0,1]$ and set $\lambda = \epsilon$. 
The APG method takes
\[
\; \mathcal{O}\!\left(
\sqrt{L_{g_1}}\, \epsilon^{-1} \log(1/\epsilon)
\;+\;
\sqrt{\frac{L_{f_{1}}}{\epsilon}}\, \log(1/\epsilon)
\right)
\]
iterations to achieve an 
\[
\left(
\left(l_f^1 + \frac{\|\mathbf{x}^*\|^2}{2}\right)\epsilon + (1 + D)\epsilon^2,\;
\left(l_g^1 + r_0\right)\epsilon
\right)
\]
-optimal solution to Problem~\eqref{p:primal},
where $D$, $l_f^1$, $l_g^1$, and $r_0$ are constants defined in~\eqref{defs_combined} and~\eqref{upp bund0}.

Moreover, assuming in addition that Assumption~\ref{init_ass} holds, let $\epsilon \in (0,1]$ and set the regularization parameter as
$\lambda = \epsilon^{\,1 - 1/\rho}$. The APG method takes
\[
\; \mathcal{O}\!\left(
\sqrt{L_{g_{1}}}\, \epsilon^{-\frac{2\rho - 1}{2\rho}} \log(1/\epsilon)
\;+\;
\sqrt{\frac{L_{f_{1}}}{\epsilon}}\, \log(1/\epsilon)
\right)
\]
iterations to achieve an 
\[
\left(
\left(l_f^1 + \frac{\|\mathbf{x}^*\|^2}{2}\right)\epsilon + (1 + D)\epsilon^2,\;
\left(l_g^1 + r_1^{\frac{\rho}{\rho-1}}\right)\epsilon
\right)
\]
-optimal solution to Problem~\eqref{p:primal},
where the constant $r_1$ is defined in~\eqref{upp bund}.
\end{theorem}

\begin{proof}
We first bound the factor $A_h$ of Lemma~\ref{prop:apg} uniformly over $\lambda$ and $\epsilon$. Fix $\x_0\in\operatorname{dom}(f)\cap\operatorname{dom}(g)$,
independent of $\lambda$ and $\epsilon$, and let
$h_{\lambda,\epsilon}:=g+\lambda f^\epsilon$. For
$0<\lambda,\epsilon\le1$,
\[
\begin{aligned}
h_{\lambda,\epsilon}(\x_0)
-h_{\lambda,\epsilon}(\x_{\lambda,\epsilon}^*)
&\le g(\x_0)-g^*+\lambda(f(\x_0)-f^*)
+\frac{\lambda\epsilon}{2}\|\x_0\|^2\\
&\le g(\x_0)-g^*+f(\x_0)-f^*
+\frac12\|\x_0\|^2.
\end{aligned}
\]
Lemma~\ref{3 bund} bounds $\|\x_{\lambda,\epsilon}^*\|$
uniformly. The strong convexity parameter is
$\mu_{\lambda,\epsilon}=\lambda\epsilon\le1$, so the prefactor
$A_{h_{\lambda,\epsilon}}$ in Lemma~\ref{prop:apg} is uniformly
bounded. Hence the distance requirement~\eqref{equ:widehatx convex}
is met after
\[
\mathcal{O}\!\left(\sqrt{\kappa}
\log\!\left(e+\frac{A}{\lambda\epsilon^3}\right)\right)
\]
iterations for an $A$ independent of $\lambda$ and $\epsilon$.
For $\lambda=\epsilon$ or
$\lambda=\epsilon^{1-1/\rho}$, the logarithm is
$\mathcal{O}(\log(e/\epsilon))$ for $\epsilon$ below a constant threshold.

It remains to compute the condition number $\kappa$. The smoothness constant is $L_{g_1}+\lambda L_{f_1}+\lambda \epsilon$ and the strong convexity parameter is $\lambda \epsilon$, so $\kappa = \mathcal{O}\!\bigl(\frac{L_{f_1}}{\epsilon}+\frac{L_{g_1}}{\lambda \epsilon}\bigr)$. Under Assumptions~\ref{ass:coer} and~\ref{a6} with $\lambda = \epsilon$, we have $\kappa = \mathcal{O}\!\bigl(\frac{L_{f_1}}{\epsilon}+\frac{L_{g_1}}{\epsilon^2}\bigr)$, and hence the complexity is $\tilde{\mathcal{O}}\!\bigl(\sqrt{L_{g_1}}\,\epsilon^{-1} + \sqrt{L_{f_1}/\epsilon}\bigr)$. Under Assumption~\ref{init_ass} with $\lambda = \epsilon^{1-1/\rho}$, $\kappa$ becomes
$\mathcal{O}\!\bigl(\frac{L_{f_1}}{\epsilon}+\frac{L_{g_1}}{\epsilon^{(2\rho-1)/\rho}}\bigr)$,
and the complexity is thus
\[
\tilde{\mathcal{O}}\!\bigl(\sqrt{L_{g_1}}\,\epsilon^{-(2\rho-1)/(2\rho)} + \sqrt{L_{f_1}/\epsilon}\bigr).
\]
Optimality follows from Lemma~\ref{thm:convex complexity}.\end{proof}

To the best of our knowledge, our analysis establishes the best iteration-complexity bound reported for regularization-based methods when the upper-level objective is convex and $g$ satisfies a $\rho$-HEB. Specifically, \citet{chen2024penalty} establish the iteration-complexity bound
\[
\mathcal{O}\!\left(\sqrt{\frac{L_{f_1}}{\epsilon}}+\sqrt{l_{f,S^g}^{\rho}L_{g_1}}\,\epsilon^{-\rho/2}\right)
\]
for obtaining an $(\mathcal{O}(\epsilon),\mathcal{O}(\epsilon))$-optimal solution, where $l_{f,S^g}$ is the subgradient bound defined in \eqref{eq:subgradient-bound-Sg}. By contrast, up to logarithmic factors, our bound reduces the exponent on $\epsilon$ from $\rho/2$ to $(2\rho-1)/(2\rho)$ for every $\rho>1$. For $\rho=2$, our bound becomes $\tilde{\mathcal{O}}(\epsilon^{-3/4})$, improving the $\tilde{\mathcal{O}}(\epsilon^{-1})$ rate established by \citet{merchav2026dynamic}. Moreover, as $\rho\to\infty$, the exponent in our bound converges to $1$, so the bound recovers the best-known $\tilde{\mathcal{O}}(\epsilon^{-1})$ complexity for the no-HEB setting \citep{merchav2026dynamic}.
Thus, unlike the HEB-based result of
\citet{chen2024penalty}, the baseline
$\tilde{\mathcal{O}}(\epsilon^{-1})$ complexity above requires no error
bound condition.

\section{Extension to the Nonconvex Setting}
\label{nonconvex sec}

This section extends Theorem~\ref{key} to the nonconvex setting. The preceding analysis assumes that both $f$ and $g$ are convex, and several key arguments rely on this assumption. In particular, Lemma~\ref{inverse}\eqref{inverse 2} invokes the convex subdifferential of the value function $v$. We drop the convexity assumptions on \(f\) and \(g\), while retaining properness, closedness, and the standing existence assumptions.

We further replace Assumptions~\ref{ass:projection-regularity}
and~\ref{init_ass}, used in Theorem~\ref{key}, with the local
counterparts introduced below. Although global projection regularity and a
global H\"olderian error bound are common in convex optimization, they can be
restrictive in nonconvex settings. The proposed local conditions retain the
regularity required by our analysis while accommodating a broader class of
nonconvex problems.
Fix
$d_0>0$ and define
\[
L_{d_0}^g:=\{\x\mid g^*\le g(\x)\le g^*+d_0\},
\qquad
\mathcal C_{d_0}:=\{c\in[f^*,p^*)\mid v(c)\le g^*+d_0\}.
\]
We now introduce the following local version of Assumption~\ref{init_ass}.
\begin{assumption}[Local H\"olderian Error Bound]
\label{ass:local-heb}
There exist constants $\alpha>0$ and $\rho\in(1,\infty)$ such that
\begin{equation}
\label{local-h}
\dist(\x,S^g)^\rho
\le \alpha\bigl(g(\x)-g^*\bigr),
\qquad \forall\,\x\in L_{d_0}^g.
\end{equation}
\end{assumption}
Assumption~\ref{ass:local-heb} covers broad classes of
nonconvex objectives. In particular, when $L_{d_0}^g$ is bounded,
Łojasiewicz-type error bounds imply this assumption for real-analytic
objectives \citep{luo1994analytic}. Analogous local HEBs, with explicit
exponents and without convexity, are also available for general polynomial systems
\citep{li2015fractional}.

We next introduce a local version of Assumption~\ref{ass:projection-regularity}.
\begin{assumption}[Local Projection Regularity]
\label{ass:local-projection-regularity}
There exists a constant $M>0$ such that, for every $c\in\mathcal C_{d_0}$
and every optimal solution $\x_c^*$ of Problem~\eqref{p:Qc first},
\begin{equation}
\label{eq:local-projection-regularity}
f(P_{S^g}(\x_c^*))-f(\x_c^*)
\le M\|P_{S^g}(\x_c^*)-\x_c^*\|.
\end{equation}
\end{assumption}
Here, the projection condition is imposed only at the levels relevant
to the local error bound, rather than at every $c\in[f^*,p^*)$; here,
$g^*$ denotes the global minimum value of $g$. In particular,
Assumption~\ref{ass:local-projection-regularity} holds if $f$ is uniformly
$M$-Lipschitz continuous on $L_{d_0}^g$.  Coercive and locally Lipschitz continuous functions also satisfy this condition uniformly for all $c\in[f^*,p^*)$, as shown in Lemma~\ref{lem:coercive-projection-regularity} in Appendix~\ref{suff_ass}.

Under these local conditions, we extend the approximation guarantees in Theorem~\ref{key} to the nonconvex setting. The main difficulty is that the value function $v$ need not be convex. In particular, the convex-subdifferential relation $-\lambda \in \partial v(c_\lambda)$ in Lemma~\ref{inverse}\eqref{inverse 2} is no longer available. We overcome this difficulty by working with the \emph{convex closure} of $v$, which restores convexity while preserving the value-function properties needed to derive the guarantees.
\subsection{Two Ingredients without Convexity}

To handle the nonconvex case, we first recall the notion of the convex closure as presented in \citet[Section~1.3.3]{bertsekas2009convex}.
\begin{definition}[Convex closure]
\label{def:conx cols}
The convex closure of a function $v : \mathbb{R} \to \overline{\mathbb{R}}$ is defined as
\[
(\operatorname{cl} v)(c) \;=\; \inf\{\, w  \mid (c,w) \in \overline{\operatorname{conv}(\operatorname{epi}(v))} \} 
\quad \forall c \in \mathbb{R},
\]
where $\operatorname{epi}(v)$ is the epigraph of $v$ and the overline denotes closure.
\end{definition}

We next state an important property of the convex closure established in \citet[Proposition~1.3.14]{bertsekas2009convex}.
\begin{proposition}
\label{simple prop}
The function $\operatorname{cl} v$ is the greatest closed convex function majorized by $v$.  
That is, for every closed convex function $h: \mathbb{R} \to \overline{\mathbb{R}}$ satisfying $h(c) \leq v(c)$ for all $c \in \mathbb{R}$,
we have $h(c) \leq (\operatorname{cl} v)(c)$ for all $c \in \mathbb{R}$.
\end{proposition}

The following lemma establishes the identities needed at each regularization-induced level $c_\lambda$: $v$ agrees with its convex closure and
$-\lambda\in\partial(\operatorname{cl}\,v)(c_\lambda)$.
The proof of Lemma~\ref{iden thm} is provided in
Appendix~\ref{sec:proof_extend_key}.

\begin{lemma}
\label{iden thm}
Let $v$ be the value function defined in \eqref{def v}.
For any $\lambda>0$, let $\x_\lambda^*\in S_\lambda$
and set $c_\lambda:=f(\x_\lambda^*)$.
Then the following properties hold.
\begin{enumerate}[(i)]
\item \label{use 11} $\x_{\lambda}^*$ is an optimal solution of Problem \eqref{p:Qc first} with $c = c_\lambda$, and consequently $v(c_\lambda) = g(\x_{\lambda}^*)$;
\item \label{use 1} $(\mathrm{cl}\, v)(c_\lambda) = v(c_\lambda)$;
\item \label{use 2} $-\lambda \in \partial (\mathrm{cl}\, v)(c_\lambda)$.
\end{enumerate}
\end{lemma}

Since the constant function $c\mapsto g^*$ is a closed convex minorant of $v$ and $v(c)=g^*$ for every $c\ge p^*$, Proposition~\ref{simple prop} implies that $\operatorname{cl} v$ also has minimum value $g^*$, attained for every $c\ge p^*$. We next establish analogues of the subgradient bounds in Lemma~\ref{kl} for $\operatorname{cl} v$. While the first bound holds on all of $\operatorname{dom}(\partial(\operatorname{cl} v))$, the sharper HEB-based bound is stated only at points where $(\operatorname{cl} v)(c)=v(c)$, because taking the convex closure may strictly decrease function values. Lemma~\ref{iden thm} shows that every regularization-induced level $c_\lambda$ satisfies this condition.
The following lemma states these bounds
and is proved in Appendix~\ref{sec:proof_extend_key}.
\begin{lemma}
\label{global KL}
For all $c \in \operatorname{dom}(\partial(\operatorname{cl} v))$, it holds that
\begin{equation}
\label{first kl}
(p^*-f^*)|\partial^0 (\operatorname{cl}\, v)(c)| \ge (\operatorname{cl}\, v)(c)-g^*.
\end{equation}
Moreover, if Assumptions~\ref{ass:local-heb}
and~\ref{ass:local-projection-regularity} hold, then for every
$c\in\operatorname{dom}(\partial(\operatorname{cl} v))$ satisfying
$v(c)\le g^*+d_0$ and $(\operatorname{cl} v)(c)=v(c)$,
\begin{equation}
\label{second kl}
\left| \partial^0 (\operatorname{cl}\, v)(c) \right|
\geq \frac{\bigl((\operatorname{cl}\,v)(c)-g^*\bigr)^{1-1/\rho}}
{M\alpha^{1/\rho}}.
\end{equation}
If \eqref{local-h} holds on $\R^n$ and
\eqref{eq:local-projection-regularity} holds for every
$c\in[f^*,p^*)$, then \eqref{second kl} holds at every
$c\in\operatorname{dom}(\partial(\operatorname{cl}v))$ satisfying
$(\operatorname{cl}v)(c)=v(c)$.
\end{lemma}

\subsection{Approximation Guarantees without Convexity}

We are now ready to generalize Theorem~\ref{key} to the nonconvex setting based on Lemmas~\ref{iden thm} and \ref{global KL}.
\begin{theorem}
\label{extend key}
For any $\lambda>0$, we have
\begin{equation}
\label{mirror s1}
g(\x_{\lambda}^*) - g^* \le (p^*-f^*)\lambda,
\end{equation}
\begin{equation}
\label{mirror s2}
f(\x_{\lambda}^*)-p^* \le 0.
\end{equation}
Moreover, suppose that Assumptions~\ref{ass:local-heb}
and~\ref{ass:local-projection-regularity} hold, and define
\[
\bar\lambda :=
\begin{cases}
\dfrac{d_0}{p^*-f^*}, & p^*>f^*,\\[4pt]
+\infty, & p^*=f^*.
\end{cases}
\]
Then, for all $\lambda \in (0,\bar\lambda]$, the feasibility gap improves to
\begin{equation}
\label{first s}
g(\x_{\lambda}^*)-g^* \le \left( M\alpha^{\frac{1}{\rho}} \lambda\right)^{\frac{\rho}{\rho-1}},
\end{equation}
while the super-optimality $f(\x_{\lambda}^*)-p^* \le 0$ continues to hold.
If the HEB holds on $\R^n$ and the projection regularity condition holds for
every $c\in[f^*,p^*)$, then \eqref{first s} holds for every $\lambda>0$.
\end{theorem}

\begin{proof}
For any $\lambda > 0$, let $c_\lambda = f(\x_{\lambda}^*)$ and set
$s_\lambda := g(\x_{\lambda}^*)-g^*$. Let $\x^*$ be an optimal solution of Problem~\eqref{p:primal}. By the optimality of $\x_{\lambda}^*$ for Problem~\eqref{penalty first},
\[
g(\x_{\lambda}^*) + \lambda c_\lambda
\le g(\x^*) + \lambda f(\x^*)
= g^* + \lambda p^*.
\]
Thus, $s_\lambda\le \lambda(p^*-c_\lambda)$. Since $s_\lambda\ge0$, we also have $c_\lambda\le p^*$, and hence
\begin{equation}
\label{nonconvex comparison}
s_\lambda \le \lambda(p^*-c_\lambda),\qquad c_\lambda\le p^*.
\end{equation}
Since $c_\lambda\ge f^*$, \eqref{nonconvex comparison} gives
$s_\lambda\le (p^*-f^*)\lambda$, which proves \eqref{mirror s1}, while $c_\lambda\le p^*$ proves \eqref{mirror s2}.

Now assume Assumptions~\ref{ass:local-heb}
and~\ref{ass:local-projection-regularity} and let
$0<\lambda\le\bar\lambda$. Then \eqref{nonconvex comparison} implies
$s_\lambda\le d_0$, so $c_\lambda\in\mathcal C_{d_0}$ whenever
$c_\lambda<p^*$. By Lemma~\ref{iden thm}\eqref{use 11},
$v(c_\lambda)=g(\x_{\lambda}^*)$, and by
Lemma~\ref{iden thm}\eqref{use 1},
$(\operatorname{cl}v)(c_\lambda)=v(c_\lambda)$. Applying
Lemma~\ref{global KL}\eqref{second kl} and using
$-\lambda\in\partial(\operatorname{cl}v)(c_\lambda)$ yields
\[
\lambda \geq \frac{s_\lambda^{1-1/\rho}}{M\alpha^{1/\rho}}.
\]
Consequently, $s_\lambda^{1-1/\rho}\le M\alpha^{1/\rho}\lambda$, and
\eqref{first s} follows. If the HEB and projection regularity conditions are
global, the same application of Lemma~\ref{global KL} is valid without the
 restriction $s_\lambda\le d_0$, proving the final claim.\end{proof}
Theorem~\ref{extend key} implies that the approximation mechanism underlying the regularization is not tied to convexity. Also note that the theorem characterizes the global minimizer of the nonconvex regularized problem, whose computation is generally intractable. Convexity is therefore needed for the algorithmic guarantees developed earlier, but not for the approximation principle itself.

\section{Numerical Experiments: Verification of the Power Law}
\label{sec:experiments}

In this section, we investigate whether the exponents in
Theorem~\ref{key} capture the observed decay of the lower- and
upper-level gaps. For convex instances satisfying the $\rho$-HEB,
the theorem gives
$g(\x_\lambda^*)-g^*=\mathcal{O}(\lambda^{\rho/(\rho-1)})$ and
$p^*-f(\x_\lambda^*)=\mathcal{O}(\lambda^{1/(\rho-1)})$.
Our experiments show that both gaps approximately follow the
predicted power laws, with fitted exponents close to the
theoretical values. This behavior is consistent across the
dimensions, HEB exponents, and upper-level objectives considered,
providing numerical evidence that both bounds are sharp in
their exponents on the tested convex instances.

We consider the lower-level objective
$g(\x) = \frac{1}{\rho}\|\mathbf A\x - \mathbf b\|_2^\rho$,
where $\mathbf A \in \R^{10 \times n}$ has Gaussian entries and
$\mathbf b=\mathbf A\x_0$.
For the upper-level objective $f$, we use Ridge
($\frac{1}{2}\|\x\|_2^2$), Lasso ($\|\x\|_1$), and elastic net
($\|\x\|_1 + \frac{1}{2}\|\x\|_2^2$).
For each choice of $f$, we vary the column dimension $n$ and the
H\"olderian exponent $\rho \in \{1.5, 2, 3, 4\}$.
In each instance, $g$ is convex and satisfies the global $\rho$-HEB
in Assumption~\ref{init_ass}.
The upper-level objective $f$ is also convex and satisfies the coercivity
condition in Assumption~\ref{ass:coer}, while the pair $(f,g)$ satisfies
the structural decomposition in Assumption~\ref{a6}.
Lemma~\ref{lem:coercive-projection} then gives
Assumption~\ref{ass:projection-regularity}, so the bounds in
Theorem~\ref{key} apply to these instances.

For each instance, we solve the regularized problem
\eqref{penalty first} for 40 logarithmically spaced values of
$\lambda\in[10^{-8},10^{-1}]$ and record both gaps.
We estimate their decay exponents by fitting the two log-log models
\[
\log_{10}(g(\x_\lambda^*)-g^*)\approx a_g+b_g\log_{10}\lambda,
\qquad
\log_{10}(p^*-f(\x_\lambda^*))\approx a_f+b_f\log_{10}\lambda
\]
by least squares. We compare the fitted slopes $b_g$ and $b_f$ with
$\rho/(\rho-1)$ and $1/(\rho-1)$, respectively.
Tables~\ref{tab:sharpness_all} and~\ref{tab:convex_upper_slopes}
report the fitted slopes for the lower- and upper-level gaps,
respectively, for all tested instances.

\begin{table}[ht]
\centering
\caption{Fitted log-log slopes for the lower-level gaps $g(\x_{\lambda}^*)-g^*$ on the convex instances with $\lambda\in[10^{-8},10^{-1}]$ and three upper-level objectives.}
\label{tab:sharpness_all}
\renewcommand{\arraystretch}{1.15}
\setlength{\tabcolsep}{2.5pt}
\small
\begin{tabular}{lccc@{\hspace{13pt}}ccc@{\hspace{13pt}}ccc@{\hspace{13pt}}ccc}
\toprule
& \multicolumn{3}{c}{$\rho=1.5$}
& \multicolumn{3}{c}{$\rho=2$}
& \multicolumn{3}{c}{$\rho=3$}
& \multicolumn{3}{c}{$\rho=4$} \\
\cmidrule(lr){2-4}\cmidrule(lr){5-7}\cmidrule(lr){8-10}\cmidrule(lr){11-13}
$n$
& Ridge & Lasso & Elastic
& Ridge & Lasso & Elastic
& Ridge & Lasso & Elastic
& Ridge & Lasso & Elastic \\
\midrule
  5
 & 2.999 & 3.000 & 2.998
 & 1.993 & 2.000 & 1.993
 & 1.473 & 1.489 & 1.478
 & 1.286 & 1.309 & 1.297 \\
 20
 & 2.998 & 2.988 & 2.992
 & 1.991 & 1.971 & 1.985
 & 1.477 & 1.449 & 1.474
 & 1.300 & 1.271 & 1.300 \\
 50
 & 3.000 & 2.999 & 2.999
 & 1.998 & 1.997 & 1.997
 & 1.493 & 1.494 & 1.493
 & 1.320 & 1.325 & 1.323 \\
100
 & 3.000 & 3.000 & 3.000
 & 1.999 & 2.000 & 1.999
 & 1.497 & 1.500 & 1.497
 & 1.328 & 1.332 & 1.329 \\
\bottomrule
\end{tabular}
\end{table}

As shown in Tables~\ref{tab:sharpness_all} and~\ref{tab:convex_upper_slopes}, the fitted slopes closely match the theoretical exponents $\rho/(\rho-1)$ and $1/(\rho-1)$ across different values of $\rho$, dimensions $n$, and upper-level objectives. Specifically, the theoretical exponent $\rho/(\rho-1)$ for $g(\x_{\lambda}^*)-g^*$ equals $3$, $2$, $1.5$, and $1.33$ for $\rho=1.5,2,3,4$, respectively, while the corresponding exponent $1/(\rho-1)$ for $p^*-f(\x_{\lambda}^*)$ equals $2$, $1$, $0.5$, and $1/3$.
Both gaps are well described by the fitted log-log
lines, with the coefficient of determination $R^2$ exceeding
$0.99$ in every tested instance.
These results provide strong numerical evidence that the bounds in Theorem~\ref{key} are nearly tight, up to multiplicative constants, for the tested convex instances.

\begin{table}[ht]
\centering
\caption{Fitted log-log slopes for the upper-level gaps
$p^*-f(\x_\lambda^*)$ on the convex instances with
$\lambda\in[10^{-8},10^{-1}]$.}
\label{tab:convex_upper_slopes}
\renewcommand{\arraystretch}{1.15}
\setlength{\tabcolsep}{2.5pt}
\small
\begin{tabular}{lccc@{\hspace{13pt}}ccc@{\hspace{13pt}}ccc@{\hspace{13pt}}ccc}
\toprule
& \multicolumn{3}{c}{$\rho=1.5$}
& \multicolumn{3}{c}{$\rho=2$}
& \multicolumn{3}{c}{$\rho=3$}
& \multicolumn{3}{c}{$\rho=4$} \\
\cmidrule(lr){2-4}\cmidrule(lr){5-7}\cmidrule(lr){8-10}\cmidrule(lr){11-13}
$n$
& Ridge & Lasso & Elastic
& Ridge & Lasso & Elastic
& Ridge & Lasso & Elastic
& Ridge & Lasso & Elastic \\
\midrule
5
& 2.000 & 2.000 & 1.998
& 0.995 & 1.000 & 0.995
& 0.482 & 0.496 & 0.487
& 0.305 & 0.324 & 0.315 \\
20
& 1.999 & 1.991 & 1.994
& 0.994 & 0.979 & 0.989
& 0.485 & 0.466 & 0.483
& 0.313 & 0.293 & 0.314 \\
50
& 2.000 & 1.999 & 1.999
& 0.999 & 0.998 & 0.997
& 0.495 & 0.496 & 0.495
& 0.325 & 0.328 & 0.327 \\
100
& 2.000 & 2.000 & 2.000
& 1.000 & 1.000 & 0.999
& 0.498 & 0.500 & 0.498
& 0.330 & 0.333 & 0.331 \\
\bottomrule
\end{tabular}
\end{table}

\section{Conclusion}
\label{conclusion}
 In this paper, we develop a value function approach to analyzing regularization-based methods for simple bilevel optimization. Through the subdifferential geometry of the value function, we quantify how the regularization parameter controls the lower-level feasibility gap and the upper-level objective gap. Under HEB, we establish sharp exponents for these bounds and identify the largest admissible order of the regularization parameter for a prescribed lower-level accuracy, with the regularity constants fixed. These bounds guide the choice of the regularization parameter and yield improved iteration complexities for the accelerated proximal gradient method under HEB, with faster rates when the smooth component $f_1$ of the upper-level objective is strongly convex.  Our results yield the best-known iteration complexities for regularization-based SBO across the entire spectrum of growth behaviors. We also extend our analysis to the non-convex setting. Finally, we provide numerical experiments that validate our theoretical bounds in convex settings.

\appendix

\section{Useful Lemmas for the Proofs}
\label{convex analysis}
In this section, we restate some classical results that will be useful in the proofs. The first lemma, adapted from Proposition~6.1.5 in \citet{bertsekas1997nonlinear}, provides conditions under which a primal-dual pair $(\x^*,\lambda^*)$ can be identified as the optimal solution-Lagrange multiplier pair without requiring convexity of $f$ and $g$. Following the terminology in \citet{bertsekas1997nonlinear}, we say $\lambda\geq 0$ is a \emph{Lagrange multiplier} for the constraint $f(\x) \leq c$ in Problem \eqref{p:Qc first} if
\[ v(c) = \min_{\x} \{ g(\x) + \lambda (f(\x)-c) \}, \]
where $v(c)$ is the optimal value of Problem \eqref{p:Qc first} as defined in \eqref{def v}.
\begin{lemma}
\label{app a1}
Suppose a pair $(\x^*,\lambda^*)$ satisfies the following conditions:
\begin{enumerate}[(i)]
\item primal feasibility: $f(\x^*) \le c$.
\item dual feasibility: $\lambda^* \ge 0$.
\item Lagrange optimality: $\x^* \in \argmin \{g(\x) + \lambda^* (f(\x)-c) \}$.
\item complementary slackness: $\lambda^*(f(\x^*)-c) = 0$.
\end{enumerate}
Then, $\x^*$ and $\lambda^*$ are an optimal solution and a Lagrange multiplier of Problem \eqref{p:Qc first}, respectively. 
\end{lemma}

The next result follows from Theorem~3.59 in \citet{beck2017first}, which characterizes the connection between the Lagrange multiplier and the subdifferential of the value function \eqref{def v}.

\begin{lemma}
\label{app a2}
For any $c \ge f^*$ and $\lambda^*\geq 0$, $\lambda^*$ is a Lagrange multiplier of Problem \eqref{p:Qc first} if and only if $-\lambda^* \in \partial v(c)$. 
\end{lemma}
To see why Lemma~\ref{app a2} holds, observe that its statement is essentially the same as that of {Theorem~3.59 in \citet{beck2017first}}. Although that theorem additionally assumes that (i) strong duality holds and (ii) the set of optimal dual solutions is nonempty, these assumptions do not affect the validity of the present lemma. Indeed, assumption~(ii) is not used anywhere in the proof of Theorem~3.59 in \citet{beck2017first}. As for the additional assumption (i), it is needed only for the implication from ``$\lambda^*$ is a Lagrange multiplier'' to $-\lambda^* \in \partial v(c)$. However, the strong-duality assumption is automatically satisfied under our definition of Lagrange multiplier. The proof of the converse implication (from $-\lambda^* \in \partial v(c)$ to $\lambda^*$ is a Lagrange multiplier) does not require strong duality. Therefore, the current statement of Lemma~\ref{app a2} follows from the proof of Theorem~3.59 in \citet{beck2017first}, even though the additional premises of that theorem are not explicitly imposed here.

The following lemma is an immediate consequence of Theorem~24.7 in \citet{rockafellar1970convex}, which establishes the boundedness of the subdifferential under suitable conditions.
\begin{lemma}
\label{app a3}
Let $f$ be a closed proper convex function with $\mathrm{dom}(f)=\mathbb{R}^n$, and $S$ be a nonempty bounded set. Then, it holds that
\[
\partial f(S) := \bigcup_{\x \in S} \partial f(\x)
\]
is nonempty and bounded.
\end{lemma}

The following lemma is a global variant of Theorem~5(ii) in \citet{bolte2017error}. In contrast to that theorem, which assumes that $\operatorname{dom}(h)$ is closed, our variant only requires the optimal solution set of $h$ to be closed, a condition better aligned with our analysis. For completeness, we include the proof.
\begin{lemma}
\label{holderkl}
Let $h$ be a proper convex function whose solution set
$H:=\argmin h$ is nonempty and closed, and let $h^*:=\min h$. Let
$\varphi\in C^0([0,\infty))\cap C^1((0,\infty))$ satisfy
$\varphi(0)=0$, with $\varphi$ concave and $\varphi'>0$. Suppose that there
exists $c>0$ such that
\[
s\varphi'(s)\ge c\varphi(s),\qquad \forall s>0,
\]
and
\[
\varphi(h(\x)-h^*)\ge \dist(\x,H),
\qquad \forall \x\in\operatorname{dom}(h).
\]
Then, for every $\x\in\operatorname{dom}(\partial h)\setminus H$,
\begin{equation*}
\varphi'(h(\x) - h^*)  \|\partial^0 h(\x)\| \ge c.
\end{equation*}
\end{lemma}
\begin{proof}
Let $\mathbf{x}\in\operatorname{dom}(\partial h)\setminus H$ and
$\mathbf{y}=P_H(\mathbf{x})$. By convexity,
\[
h(\mathbf{x})-h^*
\le \|\partial^0h(\mathbf{x})\|\,\dist(\mathbf{x},H)
\le \|\partial^0h(\mathbf{x})\|\,
\varphi(h(\mathbf{x})-h^*).
\]
Dividing by $h(\mathbf{x})-h^*>0$ and using
$s\varphi'(s)\ge c\varphi(s)$ gives
\[
1\le \|\partial^0h(\mathbf{x})\|\,
\frac{1}{c}\varphi'(h(\mathbf{x})-h^*),
\]
which proves the claim.
\end{proof}

The next lemma records the standard iteration complexity of the APG method for strongly convex composite problems. This bound follows, for example, from the results of \citet{nesterov2013gradient} and \citet[Theorem~1]{lin2014adaptive}.
\begin{lemma}
\label{prop:apg}
{
Let $h=h_1+h_2$, where $h_1$ is $\mu_h$-strongly convex and
$L_h$-smooth with $0<\mu_h\le L_h$, and $h_2$ is proper, closed, and
convex. Let $\x_h^*$ minimize $h$, and initialize APG at a point
$\x_0\in\operatorname{dom}(h)$. With
\[
A_h:=h(\x_0)-h(\x_h^*)
+\frac{\mu_h}{2}\|\x_0-\x_h^*\|^2,
\]
there are universal constants $C,c>0$ such that the strongly convex
APG scheme satisfies
\[
h(\x_k)-h(\x_h^*)
\le C A_h\exp\!\left(-c k\sqrt{\mu_h/L_h}\right).
\]
Consequently, strong convexity gives
$\|\x_k-\x_h^*\|\le\epsilon$ after
\[
\mathcal{O}\!\left(
\sqrt{\frac{L_h}{\mu_h}}
\log\!\left(e+\frac{A_h}{\mu_h\epsilon^2}\right)
\right)
\]
iterations. The constants in this bound do not depend on $h$, its
parameters, or $\epsilon$.
}
\end{lemma}


\section{Proof of Lemma~\ref{inverse}}
\label{app:approximation quality}
\begin{proof}
We first show that $(\x_{\lambda}^*,\lambda)$ is an optimal solution-Lagrange multiplier pair. Building on Lemma \ref{app a1}, it suffices to verify that the following conditions are satisfied for the pair $(\x_{\lambda}^*,\lambda)$: primal feasibility, dual feasibility, Lagrange optimality, and complementary slackness. 
\begin{enumerate}[1.]
\item Primal feasibility: Since $f(\x_{\lambda}^*) \le c = f(\x_{\lambda}^*)$, primal feasibility holds.
\item Dual feasibility: Since $\lambda \ge 0$, dual feasibility holds.
\item Lagrange optimality: Since $\x_{\lambda}^*$ is the optimal solution of Problem \eqref{penalty first}, it is also the minimizer of $g(\x)+\lambda (f(\x)-c).$
\item  Complementary slackness: $\lambda(f(\x_{\lambda}^*)-c)=0$ since $c = f(\x_{\lambda}^*)$.
\end{enumerate}

The second assertion follows from Lemma \ref{app a2}.\end{proof}

\section{\texorpdfstring{Proofs of the Main Convex Results}{Proofs of the Main Convex Results}}
\label{app:main-results-proofs}
This appendix provides the remaining proofs supporting the convex analysis in Sections~\ref{approximation quality} and~\ref{main results}.
\subsection{Proof of Lemma \ref{lem:xlambda}}
\begin{proof}
Recall that $\x_{\lambda}^*$ is the optimal solution of Problem \eqref{penalty first}. By Theorem~\ref{key}\eqref{s4}, $f(\x_{\lambda}^*) \le p^*$ for all $\lambda > 0$, so $\{\x_{\lambda}^* \mid \lambda > 0\} \subseteq \{\x \mid f(\x) \le p^*\}$. Because \( f \) is strongly convex, this family is bounded, and since \( \|\widehat{\x}_{\lambda} - \x_{\lambda}^*\| \le \epsilon \), the union \( \bigcup_{\lambda > 0} \{\widehat{\x}_{\lambda}\} \) is also bounded. By Lemma \ref{app a3}, the subdifferentials $\partial \phi_f$ and $\partial \phi_g$ over this bounded set are bounded, giving $l_f, l_g < \infty$.\end{proof}

\subsection{Proof of Lemma \ref{strongly convex complexity}}
\begin{proof}
For any $\xi_{\lambda} \in \partial \phi_f(\widehat{\x}_{\lambda})$, 
by the definition of $\phi_f$, we have
\begin{equation}
\label{fff}
f(\widehat{\x}_{\lambda}) - f(\x_{\lambda}^*) 
= \phi_f(\widehat{\x}_{\lambda}) - \phi_f(\x_{\lambda}^*) 
\le \langle \xi_{\lambda}, \widehat{\x}_{\lambda} - \x_{\lambda}^* \rangle
\le \|\xi_{\lambda}\| \, \|\widehat{\x}_{\lambda} - \x_{\lambda}^*\|
\le l_f \epsilon,
\end{equation}
where the last inequality follows from the definition of $l_f$ in \eqref{l_fg}. Adding \eqref{fff} and Theorem~\ref{key}\eqref{s4} yields $f(\widehat{\x}_{\lambda}) - p^* \le l_f \epsilon$. For any $\zeta_{\lambda} \in \partial \phi_g(\widehat{\x}_{\lambda})$, 
an argument analogous to \eqref{fff} gives
\begin{equation}
\label{ttt}
g(\widehat{\x}_{\lambda}) - g(\x_{\lambda}^*) 
\le \|\zeta_{\lambda}\| \, \|\widehat{\x}_{\lambda} - \x_{\lambda}^*\|
\le l_g \epsilon.
\end{equation}
Adding \eqref{ttt} and Theorem~\ref{key}\eqref{s3} with $\lambda = \epsilon$ gives $g(\widehat{\x}_{\lambda}) - g^* \le (l_g + p^* - f^*) \epsilon$, so $\widehat{\x}_{\lambda}$ is an 
$(l_f \epsilon, (l_g + p^* - f^*)\epsilon)$-optimal solution.

When Assumption~\ref{init_ass} holds and $\lambda=\epsilon^{1-\frac{1}{\rho}}$, $f(\widehat{\x}_{\lambda}) - f(\x_{\lambda}^*) \le  l_f \epsilon$ still holds. Adding
\eqref{ttt} and Theorem~\ref{key}\eqref{s11} with
$\lambda=\epsilon^{1-1/\rho}$ gives
$g(\widehat{\x}_{\lambda})-g^*\le
\bigl(l_g+(M\alpha^{1/\rho})^{\rho/(\rho-1)}\bigr)\epsilon$. Thus, $\widehat{\x}_{\lambda}$ is an 
$(l_f \epsilon, \bigl(l_g+(M\alpha^{1/\rho})^{\rho/(\rho-1)}\bigr)\epsilon)$-optimal solution.\end{proof}

\subsection{Proof of Lemma \ref{3 bund}}
\begin{proof}
Let $\x^*$ be an optimal solution of Problem \eqref{p:primal}. Then
\begin{equation}
\label{interm}
p^*_{\epsilon} \le f^{\epsilon}(\x^*) = p^*+ \frac{\epsilon \|\x^*\|^2}{2},
\end{equation}
where the first inequality follows from feasibility. By Theorem~\ref{key}\eqref{s4} with $f$ replaced by $f^{\epsilon}$,
\begin{equation}
\label{f9}
f^{\epsilon}(\x_{\lambda,\epsilon}^*) \le p_{\epsilon}^*.
\end{equation}
Since $f(\x_{\lambda,\epsilon}^*) \le f^{\epsilon}(\x_{\lambda,\epsilon}^*) \le p^*+\frac{\epsilon \|\x^*\|^2}{2}$ and $f$ is coercive, $\{\x_{\lambda,\epsilon}^* \mid \lambda>0, 0<\epsilon \le 1\}$ is bounded, and so is $\{\widehat{\x}_{\lambda,\epsilon}\}$ since $\|\widehat{\x}_{\lambda,\epsilon}-\x_{\lambda,\epsilon}^*\| \le \epsilon$. By Lemma \ref{app a3}, $l_f^1, l_g^1 < \infty$.\end{proof}

\subsection{Proof of Lemma \ref{uni lower}}
\begin{proof}
$r_0$ is well-defined since $p_{\epsilon}^*$ is uniformly upper bounded by \eqref{interm} and $f_{\epsilon}^* $ is lower bounded by $f^*$ by definition. 

We now prove \eqref{upp bund}. Note that to show $M_{\epsilon}$ is uniformly bounded, by definition, it suffices to show that $\partial{\phi_f^{\epsilon}}(P_{S^g}(\x_c^{\epsilon}))$ is uniformly bounded over $c\in{[f_{\epsilon}^*,p_{\epsilon}^*]}$ and $\epsilon\in(0,1]$. Let $\x_c^{\epsilon}$ be any optimal solution of Problem~\eqref{Pce}. Since
\[
f(\x_c^{\epsilon})
\le f^{\epsilon}(\x_c^{\epsilon})
\le c
{\le} p_{\epsilon}^*
\overset{\eqref{interm}}{\le}
p^*+\frac{\epsilon\|\x^*\|^2}{2},
\]
coercivity of $f$ implies that the corresponding projections
$P_{S^g}(\x_c^{\epsilon})$ are uniformly bounded over
$c\in{[f_{\epsilon}^*,p_{\epsilon}^*]}$ and $\epsilon\in(0,1]$.

Moreover,
\[
\partial\phi_f^{\epsilon}(P_{S^g}(\x_c^{\epsilon}))
=\partial\phi_f(P_{S^g}(\x_c^{\epsilon}))
+\epsilon P_{S^g}(\x_c^{\epsilon}).
\]
  Since \(P_{S^g}(\x_c^{\epsilon})\) is uniformly bounded, Lemma~\ref{app a3}
  and \(0<\epsilon\le1\) imply that both terms on the right-hand side are
  uniformly bounded. Hence
  \(\partial{\phi_f^{\epsilon}}
  (P_{S^g}(\x_c^{\epsilon}))\) is uniformly bounded, proving
  \eqref{upp bund}.\end{proof}

\subsection{Proof of Lemma \ref{thm:convex complexity}}
\begin{proof}
We first bound $f(\widehat{\x}_{\lambda,\epsilon})-f(\x_{\lambda,\epsilon}^*)$. For any $\zeta^{\epsilon} \in \partial \phi_f(\widehat{\x}_{\lambda,\epsilon})$,
\begin{equation}
\label{q2}
f(\widehat{\x}_{\lambda,\epsilon})-f(\x_{\lambda,\epsilon}^*) =\phi_f(\widehat{\x}_{\lambda,\epsilon})-\phi_f(\x_{\lambda,\epsilon}^*) \le \|\zeta^{\epsilon}\| \|\widehat{\x}_{\lambda,\epsilon}-\x_{\lambda,\epsilon}^*\| \overset{\eqref{defs_combined}}{\le}   l_f^1 \|\widehat{\x}_{\lambda,\epsilon}-\x_{\lambda,\epsilon}^*\| \overset{\eqref{equ:widehatx convex}}{\le} l_f^1 \epsilon,
\end{equation}
where the first inequality follows from convexity and the Cauchy-Schwarz inequality.
Moreover, using $a^2-b^2=(a-b)(a+b)$ and $\|\x_{\lambda,\epsilon}^*\|\le D$ from \eqref{defs_combined}, we have
\[
\left|\frac{\epsilon \|\widehat{\x}_{\lambda,\epsilon}\|^2}{2}-\frac{\epsilon \|\x_{\lambda,\epsilon}^*\|^2}{2}\right| 
\le \epsilon \max \{\|\widehat{\x}_{\lambda,\epsilon}\|, \|\x_{\lambda,\epsilon}^*\|\} \|\widehat{\x}_{\lambda,\epsilon}-\x_{\lambda,\epsilon}^*\|
\le (1+D) \epsilon^2,
\]
where the last step uses $\|\widehat{\x}_{\lambda,\epsilon}-\x_{\lambda,\epsilon}^*\| \le \epsilon$ from \eqref{equ:widehatx convex}. Combining with \eqref{q2} gives the estimate on the perturbed upper-level gap
\begin{equation}
\label{88}
f^{\epsilon}(\widehat{\x}_{\lambda,\epsilon})-f^{\epsilon}(\x_{\lambda,\epsilon}^*) \le l_f^1 \epsilon+(1+D) \epsilon^2.
\end{equation}
Therefore,
\begin{equation}
\label{last11}
\begin{split}
f^{\epsilon}(\widehat{\x}_{\lambda,\epsilon})   
&\overset{\eqref{88}}{\le} f^{\epsilon}(\x_{\lambda,\epsilon}^*) + l_f^1 \epsilon+(1+D) \epsilon^2 \\  
&\overset{\eqref{f9}}{\le} p^*_{\epsilon} + l_f^1 \epsilon+(1+D) \epsilon^2 \\  
&\overset{\eqref{interm}}{\le} p^*+ \frac{\epsilon \|\x^*\|^2}{2} + l_f^1 \epsilon+(1+D) \epsilon^2 \\  
&= p^* + \left(l_f^1+\frac{\|\x^*\|^2}{2}\right) \epsilon + (1+D) \epsilon^2,
\end{split}
\end{equation}
and since $f(\x) \le f^{\epsilon}(\x)$ for all $\x$, we obtain $f(\widehat{\x}_{\lambda,\epsilon}) \le p^* + \left(l_f^1+\frac{\|\x^*\|^2}{2}\right) \epsilon + (1+D) \epsilon^2$.

For the lower-level gap, Theorem~\ref{key}\eqref{s3} with $f$ and $f^*$ replaced by $f^{\epsilon}$ and $f_{\epsilon}^*$, respectively, gives
\begin{equation}
\label{g99}
g(\x_{\lambda,\epsilon}^*)-g^* \le (p_{\epsilon}^*-f_{\epsilon}^*) \epsilon \le r_0 \epsilon,
\end{equation}
and from the definition of $\phi_g$,
\begin{equation}
\label{ttt1}
g(\widehat{\x}_{\lambda,\epsilon})-g(\x_{\lambda,\epsilon}^*)=\phi_g(\widehat{\x}_{\lambda,\epsilon})-\phi_g(\x_{\lambda,\epsilon}^*) \le l_g^1 \|\widehat{\x}_{\lambda,\epsilon}-\x_{\lambda,\epsilon}^*\| \overset{\eqref{equ:widehatx convex}}{\le} l_g^1 \epsilon.
\end{equation}
Adding \eqref{g99} and \eqref{ttt1} yields $g(\widehat{\x}_{\lambda,\epsilon})-g^* \le (l_g^1+r_0)\epsilon$. Therefore, by \eqref{last11}, $\widehat{\mathbf{x}}_{\lambda,\epsilon}$ 
is an $\left( \left(l_f^1 + \frac{\|\mathbf{x}^*\|^2}{2}\right) \epsilon + (1+D) \epsilon^2,\; 
\left(l_g^1 + r_0\right) \epsilon \right)$-optimal solution of Problem \eqref{p:primal}. 

If Assumption~\ref{init_ass} holds and $\lambda = \epsilon^{1-\frac{1}{\rho}}$, then the gap $f(\widehat{\mathbf{x}}_{\lambda,\epsilon}) - p^*$ is still bounded by $(l_f^1 + \frac{\|\mathbf{x}^*\|^2}{2})\epsilon + (1+D)\epsilon^2$. We now bound the gap $g(\widehat{\mathbf{x}}_{\lambda,\epsilon}) - g^*$. Theorem~\ref{key}\eqref{s11}, applied with $f$ and $M$ replaced by $f^{\epsilon}$ and $M_{\epsilon}$, respectively, gives $g(\x_{\lambda,\epsilon}^*)-g^*\le
r_1^{\rho/(\rho-1)}\epsilon$, where $r_1$ is defined in
\eqref{upp bund}. Then we can bound $g(\widehat{\x}_{\lambda,\epsilon})-g(\x_{\lambda,\epsilon}^*)$ as in \eqref{ttt1}, and adding the two bounds gives
$g(\widehat{\x}_{\lambda,\epsilon})-g^*\le
(l_g^1+r_1^{\rho/(\rho-1)})\epsilon$. Thus, $\widehat{\mathbf{x}}_{\lambda,\epsilon}$ 
is an $\left( \left(l_f^1 + \frac{\|\mathbf{x}^*\|^2}{2}\right) \epsilon + (1+D) \epsilon^2,\; 
(l_g^1+r_1^{\rho/(\rho-1)})\epsilon \right)$-optimal solution of Problem \eqref{p:primal}.\end{proof}



\subsection{Proof of Lemma \ref{kl}}
Under Assumption~\ref{ass:projection-regularity}, we first
show that the $\rho$-HEB of $g$ induces a $\rho$-HEB for $v$.
Lemma~\ref{holderkl} then converts $v$'s HEB into its K\L{}
inequality in Lemma~\ref{kl}.
\begin{lemma}
\label{lem:holderian}
Suppose that $f$ and $g$ are both closed, proper, and convex,
and that Assumptions~\ref{ass:projection-regularity} and~\ref{init_ass}
hold. Then, for all
$c\ge f^*$, the value function $v$ satisfies
\begin{equation}
\label{goal 1}
M^{\rho}\alpha( v(c)-g^*) \ge \dist^{\rho}(c,[p^*,\infty)),
\end{equation}
where $M$ is the constant in
Assumption~\ref{ass:projection-regularity} and $\rho$ is the
H\"{o}lderian exponent of $g$.
\end{lemma}
\begin{proof}
Recall $\x_c^*$ is the optimal solution of Problem \eqref{p:Qc first}. By feasibility, it holds that
\begin{equation}
\label{h76 1}
f(\x_c^*) \le c.
\end{equation}
We now prove that \eqref{goal 1} holds for all $c \in [f^*, p^*)$. 
Since $p^*$ is the optimal value of Problem \eqref{p:primal} and $P_{S^g}(\x_c^*) \in S^g$, we have
\begin{equation}
\label{h77}
f(P_{S^g}(\x_c^*)) \ge p^*.
\end{equation}
By \eqref{eq:projection-regularity},
$f(P_{S^g}(\x_c^*))-f(\x_c^*)
\le M\|P_{S^g}(\x_c^*)-\x_c^*\|$.
Noting that $c \in [f^*, p^*)$ and using \eqref{h76 1}, \eqref{h77}, we obtain
\[
(p^* - c)^{\rho} 
\le M^{\rho} \|P_{S^g}(\x_c^*) - \x_c^*\|^{\rho}
\le M^{\rho} \alpha (v(c) - g^*),
\]
where the last step uses the HEB for $g$ and $g(\x_c^*) = v(c)$.

For $c \ge p^*$, inequality \eqref{goal 1} holds trivially since $v(c)= g^*$ and $\dist(c, [p^*, \infty)) = 0$. \end{proof}

\begin{proof}\textbf{of Lemma~\ref{kl}.}
By the convexity of $v$, we have $v(p^*) \ge v(c)+\partial^0 v(c) (p^*-c)$. Since $v(p^*)=g^*$, it follows that for all $c \in \operatorname{dom}(\partial v)$ with $c \le p^*$
\[
(p^*-c)|\partial^0 v(c)| \ge -(p^*-c)\partial^0 v(c)\ge v(c)-g^*.
\]
For $c>p^*$, \eqref{kl-type} clearly holds. Therefore, \eqref{kl-type} is proved.

If Assumptions~\ref{ass:projection-regularity}
and~\ref{init_ass} hold, Lemma~\ref{lem:holderian} shows
that $v$ satisfies the HEB~\eqref{goal 1}. Applying
Lemma~\ref{holderkl} with
$\varphi(s)=M\alpha^{1/\rho}s^{1/\rho}$, $h=v$, and
$H=[p^*,\infty)$ gives \eqref{value kl} for
$c\in\mathrm{dom}(\partial v)\setminus[p^*,\infty)$.
For $c\in[p^*,\infty)$, the same inequality holds because
$v(c)=g^*$.\end{proof}

\section{Proofs of Section \ref{nonconvex sec}}
\label{sec:proof_extend_key}
\subsection{A Sufficient Condition for Local Projection Regularity}
\label{suff_ass}
In the following, we show that a coercive and locally Lipschitz continuous function $f$ satisfies Assumption~\ref{ass:local-projection-regularity}, which implies that the approximation guarantee in Theorem~\ref{extend key} holds for a wide range of nonconvex problems.
\begin{lemma}[Coercivity Implies Local Projection Regularity]
\label{lem:coercive-projection-regularity}
If $f:\R^n\to\R$ is locally Lipschitz continuous and coercive, then
Assumption~\ref{ass:local-projection-regularity} holds. Moreover,
\eqref{eq:local-projection-regularity} holds with the same constant $M$ for
every $c\in[f^*,p^*)$.
\end{lemma}
\begin{proof}
Let $\x^*$ be an optimal solution of Problem~\eqref{p:primal}, and set
$K:=\{\x\mid f(\x)\le p^*\}$. Since $f$ is continuous and coercive, $K$
is compact. For any $c\in[f^*,p^*)$ and any optimal solution
$\x_c^*$ of Problem~\eqref{p:Qc first}, we have
$f(\x_c^*)\le c<p^*$, and hence $\x_c^*\in K$. Let
$\y_c:=P_{S^g}(\x_c^*)$. Because $\x^*\in S^g$,
\[
\|\y_c-\x_c^*\|\le\|\x^*-\x_c^*\|,
\]
so the family of projections $\{\y_c\}$ is also bounded. A fixed compact
ball therefore contains every such pair $(\x_c^*,\y_c)$. Local Lipschitz
continuity of $f$ yields a uniform Lipschitz constant $M$ on this ball, and
thus
\[
f(P_{S^g}(\x_c^*))-f(\x_c^*)
\le M\|P_{S^g}(\x_c^*)-\x_c^*\|.
\]
This proves the global projection regularity claim and, in particular,
Assumption~\ref{ass:local-projection-regularity}.
\end{proof}
\subsection{Proof of Lemma \ref{iden thm}}
\begin{proof}
Part \eqref{use 11} is exactly Lemma \ref{inverse}\eqref{inverse 11}: its proof in Appendix \ref{app:approximation quality} verifies the four conditions of Lemma \ref{app a1}---primal feasibility, dual feasibility, Lagrange optimality, and complementary slackness---which hold for arbitrary proper and closed $f$ and $g$ and do not require convexity. Hence $\x_{\lambda}^*$ is optimal for Problem \eqref{p:Qc first} with $c = c_\lambda$, and $v(c_\lambda) = g(\x_{\lambda}^*)$ follows since $v(c_\lambda)$ is the optimal value of that problem. 

We now prove \eqref{use 1} and \eqref{use 2}. We first show that the following inequality holds for any $c'\in \mathbb{R}$,
\begin{equation}
\label{first prove}
- \lambda (c'-c_\lambda ) +v(c_\lambda ) \le v(c').
\end{equation}
If $v(c')=+\infty$, \eqref{first prove} is immediate. Otherwise, let $\x_{c'}^*$ be an optimal solution of Problem \eqref{p:Qc first} with $c = c'$. Then, $f(\x_{c'}^*) \le c'$ and $g(\x_{c'}^*) = v(c')$. Since $\x_{\lambda}^*$ is the optimal solution of \eqref{penalty first}, we have
\[
\lambda c_\lambda  + g(\x_{\lambda}^*) =  \lambda f(\x_{\lambda}^*) + g(\x_{\lambda}^*) \le \lambda f(\x_{c'}^*) + g(\x_{c'}^*).
\]
Therefore,
\[
- \lambda (c'-c_\lambda ) +v(c_\lambda ) \le -\lambda (f(\x_{c'}^*)-c_\lambda )+g(\x_{\lambda}^*) \le g(\x_{c'}^*) = v(c'),
\]
where the first inequality uses $f(\x_{c'}^*) \le c'$ and $v(c_\lambda ) = g(\x_{\lambda}^*)$ (Lemma \ref{iden thm} \eqref{use 11}), and the second uses the optimality inequality above. Thus, \eqref{first prove} follows.

Note that \eqref{first prove} implies
\begin{equation}
\label{sandwich}
-\lambda (c' - c_\lambda ) + v(c_\lambda ) \leq (\mathrm{cl}\, v)(c') \leq v(c'),
\end{equation}
where the last inequality follows from Proposition \ref{simple prop}. 
In particular, when $c' = c_\lambda $, \eqref{sandwich} implies $(\mathrm{cl}\, v)(c_\lambda ) = v(c_\lambda )$, which proves \eqref{use 1}.

Now using $(\operatorname{cl}\, v)(c_\lambda ) = v(c_\lambda )$, \eqref{sandwich} gives $-\lambda (c'-c_\lambda ) + (\operatorname{cl}\, v)(c_\lambda ) \le (\operatorname{cl}\, v)(c')$, which implies that $-\lambda \in \partial (\operatorname{cl}\, v)(c_\lambda )$, proving \eqref{use 2}.\end{proof}

\subsection{Proof of Lemma \ref{global KL}}
\begin{proof}
By the convexity of $\operatorname{cl} v$, $(\operatorname{cl} v)(p^*) \ge (\operatorname{cl} v)(c) + \partial^0 (\operatorname{cl} v)(c)\,(p^* - c)$. Since $v(c) \ge g^*$ for all $c$, Proposition \ref{simple prop} gives $v(c) \ge (\operatorname{cl} v)(c) \ge g^*$; evaluating at $c = p^*$ yields $(\operatorname{cl} v)(p^*) = g^*$. Moreover, $\operatorname{dom}(\operatorname{cl} v)\subseteq [f^*,\infty)$ because every finite point in $\operatorname{epi}(v)$ has first coordinate at least $f^*$. It follows that for all $c \in \operatorname{dom}(\partial (\operatorname{cl} v))$ with $c \le p^*$, the subgradient is nonpositive because $\operatorname{cl}v$ is convex and constant at its minimum on $[p^*,\infty)$, and hence
\begin{equation}
  \label{subgd inquality}
(p^* - c)\bigl|\partial^0 (\operatorname{cl} v)(c)\bigr| = - (p^* - c)\, \partial^0 (\operatorname{cl} v)(c) \ge (\operatorname{cl} v)(c) - g^*.
\end{equation}
Since $p^* - c \le p^* - f^*$, this proves \eqref{first kl}; for $c \ge p^*$, the inequality is immediate.

{We first establish the local value-function error bound
\begin{equation}
\label{similar error bound}
M^{\rho} \alpha\bigl(v(c)-g^*\bigr)
\ge \dist^{\rho}(c,[p^*,\infty)),
\qquad \forall c\in\mathcal C_{d_0}.
\end{equation}
Fix $c\in\mathcal C_{d_0}$. Since $\x_c^*$ is optimal for
Problem~\eqref{p:Qc first} and
$v(c)=g(\x_c^*)\le g^*+d_0$, Assumption~\ref{ass:local-heb} gives
\begin{equation}
\label{lateruse}
\|P_{S^g}(\x_c^*) - \x_c^*\|^{\rho} \le \alpha (v(c) - g^*).
\end{equation}
Assumption~\ref{ass:local-projection-regularity} therefore yields
\[
p^*-c
\le f(P_{S^g}(\x_c^*))-f(\x_c^*)
\le M\|P_{S^g}(\x_c^*)-\x_c^*\|,
\]
where the first inequality follows from $f(P_{S^g}(\x_c^*))\ge p^*$ and $f(\x_c^*)\le c$. Raising this inequality to the power $\rho$ and using \eqref{lateruse}
proves \eqref{similar error bound}.

Now let $c\in\operatorname{dom}(\partial(\operatorname{cl}v))$ satisfy
$v(c)\le g^*+d_0$ and $(\operatorname{cl}v)(c)=v(c)$, and set
$s:=(\operatorname{cl}v)(c)-g^*=v(c)-g^*$. If $c<p^*$, then
$c\in\mathcal C_{d_0}$, so \eqref{similar error bound} and
\eqref{subgd inquality} give
\[
(p^*-c)^{\rho} \le M^{\rho}\alpha s,\qquad
s \le (p^*-c)\bigl|\partial^0(\operatorname{cl}\,v)(c)\bigr|.
\]
If $s>0$, combining these inequalities gives
$s\le M\alpha^{1/\rho}\bigl|\partial^0(\operatorname{cl}\,v)(c)\bigr|s^{1/\rho}$,
and hence
\begin{equation*}
\left| \partial^0(\operatorname{cl}\,v)(c) \right|
\geq \frac{\bigl((\operatorname{cl}\,v)(c)-g^*\bigr)^{1-1/\rho}}
{M\alpha^{1/\rho}}.
\end{equation*}
For $c\ge p^*$ or $s=0$, the right-hand side of \eqref{second kl} is zero.
This proves \eqref{second kl}. If \eqref{local-h} holds on $\R^n$ and
projection regularity holds for every $c\in[f^*,p^*)$, the same argument
establishes \eqref{similar error bound} for every $c\in[f^*,p^*)$ and hence
proves the global claim.}\end{proof}

\section{An Alternative Proof of Exact Regularization for \texorpdfstring{$\rho = 1$}{rho=1}}
\label{weak app}
In this section, we will use our framework to show that when the H{\"o}lderian exponent $\rho = 1$, the exact regularization holds. In this case, we say that the lower-level solution set $S^g$ satisfies the weak sharp minima condition \citep{2005Weak}. 
\begin{assumption}
\label{weak sharp minima}
The optimal solution set $S^g$ for the lower-level objective $g$ is said to satisfy the weak sharp minima condition if there exists a constant $\alpha > 0$ such that
\begin{equation*}
\dist(\x,S^g) \le \alpha(g(\x)-g^*),
\end{equation*}
for all $\x \in \R^n$.
\end{assumption}

We first extend Lemma \ref{lem:holderian} to the case where $g$ satisfies Assumption \ref{weak sharp minima}. For simplicity, we state the result here and omit the proof, as it follows directly from the arguments in Lemma \ref{lem:holderian}.
\begin{lemma}
\label{holder analog}
Under Assumptions~\ref{ass:coer}, \ref{a6}, and~\ref{weak sharp minima}, the solution set $\argmin v=[p^*,\infty)$ satisfies a weak sharp minima condition; that is, for all $c\ge f^*$,
\begin{equation*}
M\alpha( v(c)-g^*) \ge \dist(c,[p^*,\infty)),
\end{equation*}
where $M$ is defined in \eqref{def:M}.
\end{lemma}

Writing $r:=M\alpha$, we obtain the following analog of Lemma~\ref{kl} from Lemma~\ref{holder analog}.
\begin{lemma}
\label{kl analog}
Under Assumptions~\ref{ass:coer}, \ref{a6}, and~\ref{weak sharp minima}, for all $p^*> c \ge f^*$, if $\partial v(c)$ is non-empty, then we have
\begin{equation*}
r|\partial^0 v(c)| \ge 1,
\end{equation*}
where $\partial^0 v(c)$ denotes the smallest norm subgradient in $\partial v(c)$.
\end{lemma}

Having extended previous results to the $\rho=1$ case, we are now ready to prove the result. The intuition is that when $\lambda$ is small, it can only correspond to the subdifferential at $p^*$. This shows that the regularized problem recovers the optimal solution of \eqref{p:primal}.
\begin{proposition}
\label{exact p}
Under Assumptions~\ref{ass:coer}, \ref{a6}, and~\ref{weak sharp minima}, for $\lambda \in (0,1/r)$, we have $S_{\lambda}= S^*$, where $S^*$ and $S_{\lambda}$ are the optimal solution sets of Problem \eqref{p:primal} and Problem \eqref{penalty first}, respectively. 
\end{proposition}
\begin{proof}
For any $\lambda \in (0,1/r)$, Lemma \ref{inverse} yields $-\lambda \in \partial v(f(\x_\lambda^*))$, so $r|\partial^0 v(f(\x_\lambda^*))|<1$. By Lemma \ref{kl analog}, this implies $f(\x_\lambda^*) \ge p^*$ (otherwise the lemma would be violated). Since $\x_\lambda^*$ is optimal for Problem \eqref{penalty first}, $g(\x_\lambda^*) + \lambda f(\x_\lambda^*) \le g(\x^*) + \lambda f(\x^*) = g^* + \lambda p^*$, and since $g(\x^*) \le g(\x_\lambda^*)$, we get $f(\x_\lambda^*) \le p^*$. Thus $f(\x_\lambda^*) = p^*$, and by Lemma \ref{inverse}, $\x_\lambda^*$ is optimal for Problem \eqref{p:Qc first} with $c = p^*$, giving $g(\x_\lambda^*) = g^*$. Hence $\x_\lambda^*$ is optimal for Problem \eqref{p:primal}.

Conversely, any $\mathbf{x}^*$ optimal for Problem \eqref{p:primal} satisfies $f(\mathbf{x}^*) = p^*$ and $g(\mathbf{x}^*) = g^*$, so $g(\mathbf{x}^*) + \lambda f(\mathbf{x}^*) = g(\mathbf{x}_\lambda^*) + \lambda f(\mathbf{x}_\lambda^*)$, meaning $\mathbf{x}^*$ is also optimal for Problem \eqref{penalty first}.\end{proof}
\bibliography{ref}

\end{document}